\documentclass[11pt]{amsart}
\usepackage{amsmath, amssymb, amsthm}
\usepackage{hyperref}
\usepackage{tikz}
\usepackage{subfigure}
\usepackage{ytableau}
\usepackage{array}
\usepackage{amsfonts}
\usepackage{mathtools}
\theoremstyle{plain}
\newtheorem{theorem}{Theorem}[section]
\newtheorem{lemma}[theorem]{Lemma}

\newtheorem{proposition}[theorem]{Proposition}
\newtheorem{conjecture}[theorem]{Conjecture}

\newtheorem{case}[]{Case}

\numberwithin{equation}{section}

\begin{document}
	\title[Zeros in The Character Table of The Symmetric Group
	]{Refinement of Lower Bound for the Number of Zeros in the Character Table of the Symmetric Group} 
	\author{Jayanta Barman}
	\address{Jayanta Barman\\ 
		Indian Institute of Technology Kharagpur \\Department of Mathematics \\
		Kharagpur-721302,  India.} 
	\email{b1999jayanta@gmail.com}
	
	\author{Kamalakshya Mahatab}
	\address{Kamalakshya Mahatab\\ 
		Indian Institute of Technology Kharagpur \\ Department of Mathematics \\
		Kharagpur-721302, India.} 
	\email{accessing.infinity@gmail.com, kamalakshya@maths.iitkgp.ac.in}

	
	\subjclass[2020]{20C30, 11P82, 05A17, 60C05}
	\keywords{Zeros in character tables, symmetric groups, partition function, $t$-core partitions, Maya diagrams, Chen--Stein method}
	
	\begin{abstract}
		Let $Z(N)$ denote the number of zeros in the character
		table of the symmetric group $S_N$, and let $p(N)$ denote
		the number of partitions of $N$. We prove 
		\begin{align*}
			Z(N)\geq \frac{2p(N)^2}{\log N}
			\left(1-\frac{4\log\log N-B}{2\log N}
			+O\left(\frac{(\log\log N)^4}{(\log N)^2}\right)\right),
		\end{align*}
		where $B=2-4\gamma+4\log\frac{2\pi}{\sqrt{6}}$
		and $\gamma$ is the Euler--Mascheroni constant. This result refines the authors’ earlier lower bound.
	\end{abstract}
	
	\maketitle
	\section{Introduction} 
	The study of zeros in character tables is a classical problem
	in the representation theory of finite groups. Linear characters
	never vanish. However, a classical theorem of Burnside
	\cite{burnside1904arithmetical} states that every nonlinear
	irreducible character of a finite group vanishes at some group
	element. Malle, Navarro and Olsson \cite{malle2000zeros}
	strengthened this result by showing that such an element
	can be chosen to have prime power order. Gallagher \cite{gallagher1966zeros} studied character values
	on large conjugacy classes. Chillag \cite{chillag1999zeros}
	related the number of zeros in character tables to the sizes
	of centralizers. Morotti and Tong-Viet
	\cite{morotti2021proportions} studied the proportion of
	vanishing elements in finite groups. More recently, Hung,
	Moret\'o and Morotti \cite{hung2023common} investigated
	common zeros of irreducible characters. The character values of several families of finite groups,
	including symmetric groups, alternating groups and finite
	Coxeter groups, admit interesting combinatorial interpretations,
	as discussed in \cite{barman1,barman}.
	In this article, we investigate the asymptotic behaviour of the number of zeros in the character table of $S_N$.
	
	Recall that the partitions of $N$ parametrize both the irreducible characters and the conjugacy classes of $S_N$. For two partitions $\lambda$ and $\mu$ of $N$, let $\chi_{\lambda}(\mu)$ denote the value of the irreducible character corresponding to $\lambda$ on the conjugacy class of cycle type $\mu$. By the Murnaghan--Nakayama rule \cite{fulton1991j}, all these values are integers. Let $p(N)$ denote the number of partitions of $N$, so the character table of $S_N$ has $p(N)^2$ entries, and let $Z(N)$ denote the number of zeros in it. Based on large-scale Monte Carlo simulations, Miller and Scheinerman \cite{miller2025large} proposed the following conjecture.
	
	\begin{conjecture}\label{conjec}
		$\frac{Z(N)}{p(N)^2}\sim\frac{2}{\log N}$ as $N\to\infty$.
	\end{conjecture}
	
	Based on numerical evidence, Miller and Scheinerman
	\cite{miller2025large} observed that most zeros are of a
	special type. They introduced the notions of Type-I and
	Type-II zeros. Let $c_t(N)$ denote the number of $t$-core
	partitions of $N$. If $\lambda$ is a $t$-core and the
	largest part of $\mu$ is $t$, then $\chi_\lambda(\mu)=0$.
	Such zeros are called Type-I zeros. More generally, if
	$\lambda$ is a $t$-core and $\mu$ contains a part of size
	$t$, not necessarily its largest part, then
	$\chi_\lambda(\mu)=0$. Such zeros are called Type-II zeros.
	Let $Z_{\mathrm{I}}(N)$ and $Z_{\mathrm{II}}(N)$ denote
	the numbers of Type-I and Type-II zeros, respectively.
	Since every Type-I zero is also a Type-II zero, we have
	\begin{align*}
		Z_{\mathrm{I}}(N)\leq Z_{\mathrm{II}}(N)\leq Z(N).
	\end{align*}
	
	To estimate these numbers, we need the asymptotic behaviour of $p(N)$. In 1918, Hardy and Ramanujan \cite{hardy1918asymptotic} proved, using the circle method, that
	\begin{align*}
		p(N)\sim\frac{1}{4N\sqrt{3}}\exp\left(\frac{2\pi}{\sqrt{6}}\sqrt{N}\right).
	\end{align*}
	A refinement of this formula follows from Rademacher's formula \cite{rademacher1938partition}:
	\begin{align}\label{eq-hardy}
		p(N)=\frac{1}{4N\sqrt{3}}\exp\left(\frac{2\pi}{\sqrt{6}}\sqrt{N}\right)\left(1+O\left(N^{-\frac{1}{2}}\right)\right).
	\end{align}
	We use these estimates throughout the paper.
	
	In \cite{barman1}, we proved that
	\begin{align*}
		Z_{\mathrm{I}}(N)\ge \frac{2p(N)^2}{\log N}\left(1+O\left(\frac{\log\log N}{\log N}\right)\right).
	\end{align*}
	In particular, $Z(N)\geq (2+o(1))\frac{p(N)^2}{\log N}$. In this article, we find the second term of this lower bound.
	
	\begin{theorem}\label{theorem-1.2}
		As $N\to \infty$, we have
		\begin{align*}
			Z(N)\ge \frac{2\,p(N)^{2}}{\log N}\left(1-\frac{4\log \log N-B}{2\log N}+O\left(\frac{(\log\log N)^4}{(\log N)^2}\right)\right),
		\end{align*}
		where $B=2-4\gamma +4\log \frac{2\pi}{\sqrt{6}}$.
	\end{theorem}
	Under Conjecture~\ref{conjec} and the result in
	\cite{miller2025large}, the above theorem gives the
	optimal first term. We believe that Theorem~\ref{theorem-1.2}
	gives the optimal second term. The above lower bound for
	$Z(N)$ follows from the refined lower bounds for the numbers
	of Type-I and Type-II zeros. In \cite{barman1}, we proved
	the lower bound for $Z(N)$ by considering only Type-I zeros.
	Here, the refinement requires the consideration of Type-II
	zeros and a further refinement of the estimate for the number
	of Type-I zeros, which we state in the following theorem.
	%
	

	\begin{theorem}\label{thm-typeI3}
		As $N\to\infty$, we have
		\begin{equation}\label{eq-5.28}
			Z_I(N)=\frac{2\,p(N)^{2}}{\log N}\left(1-\frac{2\eta_N}{\log N}+\frac{4\bigl(\eta_N^2-\eta_N+\zeta(2)-1\bigr)}{(\log N)^{2}}+O\!\left(\frac{(\log \log N)^3}{(\log N)^{3}}\right)\right),
		\end{equation}
		where $\eta_N=\log \log N+\gamma+\log\frac{\sqrt6}{2\pi}$ and $\zeta(2)=\frac{\pi^{2}}{6}.$
	\end{theorem}
	Our second main result gives a lower bound for the number of 
	Type-II zeros that are not Type-I zeros.
	
	\begin{theorem}\label{thm-typeII1}
		As $N\to\infty$, we have
		\begin{align*}
			\frac{Z_{\mathrm{II}}(N)-Z_{\mathrm{I}}(N)}{p(N)^2}
			\geq \frac{2}{(\log N)^2}
			+O\left(\frac{(\log\log N)^4}{(\log N)^3}\right).
		\end{align*}
	\end{theorem}
	The additional contribution to $Z_{II}(N)-Z_I(N)$ comes
	from the number of pairs $(\lambda,\mu)$ such that $\lambda$
	is a $\mu_2$-core but not a $\mu_1$-core, where $\mu_1$ and
	$\mu_2$ are the largest and second largest parts of $\mu$,
	respectively.
	To prove the above theorem, we use the Maya diagram representation 
	of partitions (see \cite[Section~2]{betea2019periodic} and 
	\cite[Section~2.2]{albion2025character}) and the characterization 
	of core partitions in terms of their Maya diagrams. We also use 
	a probabilistic approach based on the Stein--Chen method, which 
	provides a Poisson approximation for the distribution of sums 
	of dependent Bernoulli random variables. These tools are discussed 
	in detail in Sections~\ref{sec-Maya} and \ref{sec-cstN}.

	Throughout the following sections, we let
	$\Lambda=\frac{\sqrt{6N}}{\pi}$, 
	$q=\exp\left(-\frac{1}{\Lambda}\right)$, 
	$b=\log\Lambda$, $u_\ell=b\Lambda q^\ell$, 
	and $v_\ell=\ell q^\ell$.
	
	The paper is organized as follows. In Section~\ref{sec-preli}, we discuss the Murnaghan--Nakayama rule and the formulas for Type-I and Type-II zeros. In Sections~\ref{sec-Maya} and~\ref{sec-cstN}, we introduce Maya diagrams, describe the correspondence between partitions and particle-hole configurations, and use a probabilistic approach to estimate $c_{s,t}(N)$, the number of partitions of $N$ which are both $s$-cores and $t$-cores. In Section~\ref{sec-ZIN}, we prove 
	Theorem~\ref{thm-typeI3}. Finally, in Section~\ref{sec-ZIIN}, we prove Theorem~\ref{thm-typeII1} and use it to establish Theorem~\ref{theorem-1.2}.
	
	\section{Combinatorics of Young Tableaux}\label{sec-preli}
	For a box $b$ in the Young diagram of a partition $\lambda$, 
	the corresponding hook $h$ consists of the box $b$, all boxes 
	to its right in the same row, and all boxes below it in the 
	same column. The hook length $\ell(h)$ is the number of boxes 
	in $h$. For example, the hook lengths of the partition 
	$\lambda=(5,3,2)$ are shown in the following figure.
	\begin{figure}[htbp]
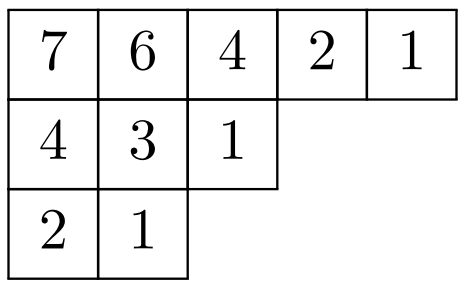

		\centering
		\ytableausetup{centertableaux}
		\begin{ytableau}
			7 & 6 & 4 & 2 & 1 \\
			4 & 3 & 1 \\
			2 & 1
		\end{ytableau}
		\caption{Hook lengths for $\lambda=(5,3,2)$.}
		\label{fig-1}
	\end{figure}
	The height of a hook $h$, denoted by $\mathrm{ht}(h)$, is one 
	less than the number of rows occupied by $h$. Each hook $h$ 
	corresponds to a border strip $\mathrm{bs}(h)$ along the boundary 
	of the Young diagram, joining the rightmost and bottommost boxes 
	of $h$. Removing this border strip gives a smaller Young diagram.
	
	A partition is called a $t$-core if none of its hook lengths 
	is divisible by $t$. For example, Figure~\ref{fig-1} shows that 
	$(5,3,2)$ is a $5$-core partition.
	
	We now recall the Murnaghan--Nakayama rule, which is used to 
	compute the irreducible character values of $S_N$.
	\begin{theorem}[Murnaghan--Nakayama rule]\label{theorem-2.1}
		Let $t\le N$, and let $\sigma=\tau\cdot\rho\in S_N$, where $\rho$ is a $t$-cycle and $\tau\in S_{N-t}$ has disjoint support from $\rho$. Then
		\begin{align*}
			\chi_\lambda(\sigma)
			=
			\sum_{\substack{h\in\lambda\\ \ell(h)=t}}
			(-1)^{\mathrm{ht}(h)}
			\chi_{\lambda\setminus \mathrm{bs}(h)}(\tau).
		\end{align*}
	\end{theorem}
	Here, $\lambda\setminus \mathrm{bs}(h)$ denotes the partition obtained by removing the border strip $\mathrm{bs}(h)$ from $\lambda$. The Murnaghan--Nakayama rule immediately yields the following criterion for vanishing character values.
	\begin{lemma}\label{lemma-2.2}
		Let $\lambda$ and $\mu$ be two partitions of $N$. If $\mu$ has a part of size $t$  and $\lambda$ is a $t$-core, then $\chi_{\lambda}(\mu)=0.$
	\end{lemma}
	
	If $\mu$ is a partition of $N$ with the largest part $t$ and $\lambda$ is a $t$-core partition, then the above lemma implies that $\chi_{\lambda}(\mu)=0.$ This set of pairs $(\lambda, \mu)$ gives $c_t(N)p_t(N-t)$ zeros, where $p_t(n)$ denotes the number of partitions of $n$ into parts of size at most $t$. Since the sets of partitions with different largest parts are disjoint, summing over all $t$ gives
	\begin{align}\label{eq-ZIE}
		Z_I(N)= \sum_{t=1}^{N} c_t(N)p_t(N-t).
	\end{align}
	Let $c_{s,t}(N)$ denote the number of partitions of $N$ that are
	both $s$-cores and $t$-cores. Let $D_2(N)$ denote the number of
	pairs $(\lambda,\mu)$ of partitions of $N$ such that $\mu$ has
	at least two parts and $\lambda$ is a $\mu_2$-core but not a
	$\mu_1$-core, where $\mu_1$ and $\mu_2$ are the largest and
	second largest parts of $\mu$, counted with multiplicity.
	Clearly, we must have $\mu_1>\mu_2$. Every such pair is a Type-II zero which is not a Type-I zero, so $D_2(N)\le Z_{\rm II}(N)-Z_{\rm I}(N)$. By the Murnaghan--Nakayama rule (Theorem~\ref{theorem-2.1}) 
	and Lemma~\ref{lemma-2.2}, the exact formula for $D_2(N)$ is 
	\begin{align}\label{eq-D2}
		D_2(N)=\sum_{s>t\ge 1}\left(c_t(N)-c_{s,t}(N)\right)p_t(N-s-t),
	\end{align}
	where $p_t(0)=1$ and $p_t(m)=0$ for $m<0$.
	\section{Maya Diagrams and Probabilistic Analysis}\label{sec-Maya}
	In this section, we employ the Maya diagram representation
	of partitions to develop a probabilistic framework for
	studying $t$-core partitions.
	\subsection{Partitions as particles and holes}
	We use the Maya diagram representation of partitions,
	which is equivalent to the classical abacus representation
	(see \cite[Section~2.7]{james},
	\cite[Section~2]{betea2019periodic} and
	\cite[Section~2.2]{albion2025character}).
	
	We consider the set $\mathbb{Z}+\frac{1}{2}$. 
	For a partition $\lambda=(\lambda_1,\lambda_2,\ldots)$ 
	with $\lambda_1\geq\lambda_2\geq\cdots\geq 0$, we place 
	a particle at each position $\lambda_i-i+\frac{1}{2}$ 
	for $i=1,2,\ldots$, and a hole at every other position. 
	All sufficiently far-left positions contain particles, 
	and all sufficiently far-right positions contain holes. 
	Moving a particle from position $y$ to a hole at $y-\ell$ 
	removes a rim hook of length $\ell$ from $\lambda$, and 
	every rim hook of length $\ell$ arises in this way exactly 
	once \cite[2.7]{james}. Since hooks and rim hooks of the same 
	length correspond, $\lambda$ has a hook of length $\ell$ 
	if and only if there is a hole at some position $x$ and 
	a particle at $x+\ell$.
	
	For $\ell\in\{s,t\}$, we call a pair of positions 
	$(x,x+\ell)$ an \emph{edge} of length $\ell$. Let 
	$X_\alpha$ be the indicator random variable associated 
	with the edge $\alpha=(x,x+\ell)$, defined by
	\begin{align*}
		X_\alpha=
		\begin{cases}
			1, & \text{if there is a hole at $x$ and a particle 
				at $x+\ell$},\\
			0, & \text{otherwise}.
		\end{cases}
	\end{align*}
	We say that an edge $\alpha$ is present if $X_\alpha=1$. Let
	\begin{align*}
		W=\sum_{\alpha}X_\alpha
	\end{align*}
	be the number of present edges of length $s$ or $t$.
	
	\begin{lemma}\label{lemma-core}
		A partition $\lambda$ is both an $s$-core and a 
		$t$-core if and only if $W=0$.
	\end{lemma}
	
\begin{figure}[htbp]
		\centering
		\begin{tikzpicture}[x=0.85cm]
			\draw (-6.3,0)--(6.3,0);
			
			\foreach \x in {-5.5,-4.5,-3.5,-0.5,1.5,4.5}
			\node at (\x,0) {$\bullet$};
			
			\foreach \x in {-2.5,-1.5,0.5,2.5,3.5,5.5}
			\node[fill=white,inner sep=0pt] at (\x,0) {$\circ$};
			
			\foreach \n in {-11,-9,...,11}
			\node[below=5pt] at (\n/2,0) {$\frac{\n}{2}$};
			
			\draw[blue] (-2.5,0.12) to[bend left=50]
			node[above] {$\ell=4$} (1.5,0.12);
			
			\draw[red] (0.5,0.12) to[bend left=65]
			node[above] {$\ell=4$} (4.5,0.12);
			
			\node at (-6.6,0) {$\cdots$};
			\node at (6.6,0) {$\cdots$};
			
			\node at (0,-1.2) {$\bullet$ Particle
				\qquad $\circ$ Hole};
		\end{tikzpicture}
		\caption{Maya diagram of $\lambda=(5,3,2)$ showing 
			the two hooks of length $4$.}
		\label{fig-maya}
	\end{figure}
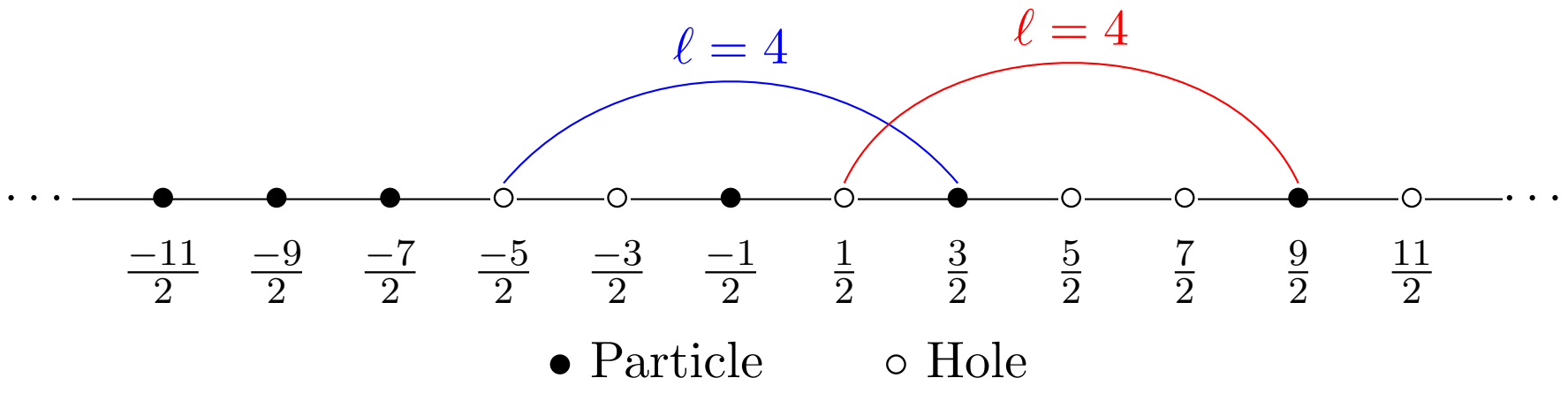

	\begin{proof}
		It suffices to show that $\lambda$ is a $t$-core if 
		and only if no edge of length $t$ is present.
		If an edge of length $t$ is present, then $\lambda$ 
		has a hook of length $t$, and hence it is not a $t$-core.
		
		Conversely, suppose that $\lambda$ is not a $t$-core. 
		Then $\lambda$ has a hook of length $kt$ for some 
		integer $k\geq 1$. Thus, there is a hole at some 
		position $x$ and a particle at $x+kt$. Consider the 
		positions $x,x+t,\ldots,x+kt$. Since the first position 
		contains a hole and the last position contains a 
		particle, there exists an integer $0\leq j<k$ such 
		that there is a hole at $x+jt$ and a particle at 
		$x+(j+1)t$. Hence, the edge $(x+jt,x+(j+1)t)$ of 
		length $t$ is present. This completes the proof.
	\end{proof}
	Consider the partition $\lambda=(5,3,2)$ of $N=10$, whose 
	Young diagram with hook lengths is given in 
	Figure~\ref{fig-1}. The positions of the particles in the 
	corresponding Maya diagram are determined by $x_i=\lambda_i-i+\frac{1}{2}$, $ i\geq 1.$
	Thus, the particles are located at the positions
	\begin{align*}
		\frac{9}{2},\frac{3}{2},-\frac{1}{2},
		-\frac{7}{2},-\frac{9}{2},-\frac{11}{2},\ldots,
	\end{align*}
	and all the remaining positions in 
	$\mathbb{Z}+\frac{1}{2}$ are occupied by holes.
	The corresponding Maya diagram is illustrated in 
	Figure~\ref{fig-maya}.
	
	\subsection{The independent model}
	Following the probabilistic approach of Fristedt
	\cite{fristedt1993structure}, we consider an independent
	particle--hole model as described in
	\cite[Section~2]{betea2019periodic}.
	Let $\mathbb{P}$ be the probability measure under which 
	the particle occupancies at different positions are independent, 
	with
	\begin{align*}
		\pi_x:=\mathbb{P}(\text{particle at }x)
		=\frac{1}{1+q^{-x}}.
	\end{align*}
	Then
	\begin{align}\label{eq-pi}
		\pi_x&\leq\min\left(1,q^x\right),\qquad
		1-\pi_x=\frac{1}{1+q^x}
		\leq\min\left(1,q^{-x}\right),\qquad
		\pi_{-x}=1-\pi_x.
	\end{align}
	\section{Explicit Estimates for \texorpdfstring{$c_{s,t}(N)$}{cst(N)}}\label{sec-cstN}
	Throughout this section, let $\mathbb{P}_N$ denote
	the uniform probability measure on the set of partitions
	of $N$, and let $\mathbb{E}_N$ denote the corresponding
	expectation. We establish the following lemmas, which are
	crucial to the proof of Theorem~\ref{thm-typeII1}.
	Put $u=u_t$ and $w=u_s$. We restrict our attention to the range
	\begin{align}\label{eq-range}
		b^{-2}\leq w<u\leq H,
		\qquad \text{where } H=7\log b.
	\end{align}
	Let $K=2\log b$ and $\theta_N=K^2e^{-K}+\Lambda^{-\frac{1}{2}}$. In the prescribed range, $s>t$ and, for $\ell\in\{s,t\}$,
	\begin{align}\label{eq-size}
		\Lambda\leq\ell=\Lambda(b+\log b-\log u_\ell)\leq 2\Lambda b.
	\end{align}
	Hence, for sufficiently large $N$,
	\begin{align}\label{eq-range1}
		(1-q)^{-1}\leq2\Lambda,\qquad q^\ell\leq\frac12,\qquad v_\ell\leq2H.
	\end{align}
	\begin{lemma}\label{lemma-2.1}
		Let $v_t=tq^t$. Then
		\begin{align*}
			v_t=u_t+u_t\frac{\log b-\log u_t}{b}.
		\end{align*}
		For $u=u_t$ and $w=u_s$ satisfying \eqref{eq-range},
		we have, for sufficiently large $N$,
		\begin{align*}
			u\leq v_t\leq u+\frac{3u\log b}{b}
			\qquad\text{and}\qquad w\leq v_s.
		\end{align*}
	\end{lemma}
	
	\begin{proof}
		Using $u_t=b\Lambda q^t$, $q=\exp(-1/\Lambda)$,
		and $b=\log\Lambda$, we obtain
		\begin{align*}
			t&=\Lambda\left(\log\Lambda+\log b-\log u_t\right)=\Lambda\left(b+\log b-\log u_t\right).
		\end{align*}
		Hence,
		\begin{align*}
			v_t=tq^t
			&=\Lambda\left(b+\log b-\log u_t\right)
			\frac{u_t}{b\Lambda}=u_t+u_t\frac{\log b-\log u_t}{b}.
		\end{align*}
		By \eqref{eq-range}, we have
		$b^{-2}\leq u\leq H<b$ for sufficiently large $N$.
		Therefore,
		\begin{align*}
			0\leq\log b-\log u\leq 3\log b.
		\end{align*}
		Since $u=u_t$, it follows that
		\begin{align*}
			u\leq v_t\leq u+\frac{3u\log b}{b}.
		\end{align*}
		Similarly, since $w=u_s$, we obtain $w\leq v_s$.
		This completes the proof.
	\end{proof}
	By Proposition~3.7$(iv)$ of \cite{barman1}, which applies since $t$ satisfies \eqref{eq-size}, we have
	\begin{align}\label{eq-ct}
		\frac{c_t(N)}{p(N)}=e^{-v_t}+O\left(\frac{b^{4}}{\Lambda}\right).
	\end{align}
	We now state the main result of this section, which we prove using Maya diagrams and the Chen--Stein method \cite{Arratia}.
	\begin{lemma}\label{lemma-cstN}
		For $u=u_t$ and $w=u_s$ satisfying \eqref{eq-range}, 
		we have, uniformly for sufficiently large $N$,
		\begin{align}\label{eq-cst}
			\frac{c_{s,t}(N)}{p(N)}
			\leq e^{-v_t-v_s}
			+O\left(\frac{(\log b)^2}{b}\right).
		\end{align}
	\end{lemma}
	Before proceeding to the proof of the above lemma, we first establish some auxiliary results.
	\begin{lemma}\label{lemma-edge}
		Let $\ell\geq 1$ with $q^\ell\leq\frac12$, and let 
		$\mu_\ell=\sum_x\mathbb{E}X_{(x,x+\ell)}$. 
		Then, for every edge $\alpha$ of length $\ell$, we have
		\begin{align*}
			\mathbb{E}X_\alpha
			\leq\frac{q^\ell}{1-q^\ell}\leq 2q^\ell
			\qquad\text{and}\qquad
			\mu_\ell=\frac{\ell q^\ell}{1-q^\ell}
			=\frac{v_\ell}{1-q^\ell}.
		\end{align*}
	\end{lemma}
	
	\begin{proof}
		Let $g(x)=\frac{1}{1+q^x}$. Then $1-\pi_x=g(x)$, 
		and $g(x)\to 0$ as $x\to-\infty$ and $g(x)\to 1$ 
		as $x\to+\infty$. A direct computation gives
		\begin{align*}
			g(x+\ell)-g(x)
			&=\frac{q^x-q^{x+\ell}}
			{(1+q^x)(1+q^{x+\ell})}=\frac{q^x(1-q^\ell)}
			{(1+q^x)(1+q^{x+\ell})}.
		\end{align*}
		Thus, by independence, we have
		\begin{align*}
			\mathbb{E}X_{(x,x+\ell)}
			&=(1-\pi_x)\pi_{x+\ell}=\frac{1}{1+q^x}
			\frac{q^{x+\ell}}{1+q^{x+\ell}}=\frac{q^\ell}{1-q^\ell}
			\left(g(x+\ell)-g(x)\right).
		\end{align*}
		Since $0\leq g(x+\ell)-g(x)\leq 1$, we obtain
		\begin{align*}
			\mathbb{E}X_\alpha
			\leq\frac{q^\ell}{1-q^\ell}\leq 2q^\ell.
		\end{align*}
		Summing over $x\in\mathbb{Z}+\frac{1}{2}$ and cancelling 
		the common terms, we obtain
		\begin{align*}
			\sum_{x\in\mathbb{Z}+\frac{1}{2}}
			\left(g(x+\ell)-g(x)\right)&=\lim_{M\to\infty}
			\left(
			\sum_{M-\ell\leq x<M}g(x+\ell)
			-\sum_{-M<x\leq-M+\ell}g(x)
			\right)\\
			&=\ell\times 1-\ell\times 0=\ell,
		\end{align*}
		where $M$ runs over the positive integers. Hence,
		\begin{align*}
			\mu_\ell
			&=\sum_x\mathbb{E}X_{(x,x+\ell)}=\frac{q^\ell}{1-q^\ell}
			\sum_x\left(g(x+\ell)-g(x)\right)=\frac{\ell q^\ell}{1-q^\ell}
			=\frac{v_\ell}{1-q^\ell}.
		\end{align*}
		This completes the proof.
	\end{proof}
	
	\begin{lemma}\label{lemma-pN}
		For $1\leq m\leq 2\Lambda b$, we have
		\begin{align*}
			p(N-m)\leq 2q^m p(N)
		\end{align*}
		for sufficiently large $N$.
	\end{lemma}
	
	\begin{proof}
		Since $m=o(N)$, we have
		\begin{align*}
			\frac{2\pi}{\sqrt{6}}
			\left(\sqrt{N}-\sqrt{N-m}\right)
			&\geq\frac{2\pi}{\sqrt{6}}\frac{m}{2\sqrt{N}}=\frac{\pi m}{\sqrt{6N}}
			=\frac{m}{\Lambda}.
		\end{align*}
		Hence, by the Hardy--Ramanujan formula (\ref{eq-hardy}), we obtain
		\begin{align*}
			\frac{p(N-m)}{p(N)}
			&\leq\frac{N}{N-m}q^m
			\left(1+O(N^{-\frac{1}{2}})\right)\leq 2q^m
		\end{align*}
		for sufficiently large $N$.
	\end{proof}
	
	\begin{lemma}\label{lemma-edgeN}
		For every edge $\alpha$ of length $\ell\in\{s,t\}$, 
		we have
		\begin{align*}
			\mathbb{P}_N(X_\alpha=1)\leq 2q^\ell.
		\end{align*}
	\end{lemma}
	
	\begin{proof}
		Let $\alpha=(x,x+\ell)$. Suppose that $\lambda\vdash N$ 
		has a hole at $x$ and a particle at $x+\ell$. Moving 
		this particle from $x+\ell$ to $x$ removes a rim hook 
		of length $\ell$ from $\lambda$ and gives a partition 
		$\lambda'$ of $N-\ell$. For a fixed edge $\alpha$, 
		the map $\lambda\mapsto\lambda'$ is injective, since 
		we recover $\lambda$ by moving the particle from $x$ 
		to $x+\ell$. Thus, the number of such partitions 
		$\lambda$ is at most $p(N-\ell)$. Hence, by 
		Lemma~\ref{lemma-pN} and \eqref{eq-size}, we obtain
		\begin{align*}
			\mathbb{P}_N(X_\alpha=1)
			\leq\frac{p(N-\ell)}{p(N)}
			\leq 2q^\ell.
		\end{align*}
		This completes the proof.
	\end{proof}
	We now state the Chen--Stein theorem 
	\cite[Theorem 1]{Arratia} in the form needed here.
	
	\begin{lemma}[Chen--Stein]\label{lemma-CS}
		Let $\{X_\alpha\}$ be a finite collection of indicator 
		random variables and $W=\sum_\alpha X_\alpha$. For 
		each $\alpha$, let $\mathcal{N}_\alpha$ be a set of 
		indices containing $\alpha$ such that $X_\alpha$ is 
		independent of the collection 
		$\{X_\beta:\beta\notin\mathcal{N}_\alpha\}$. Then
		\begin{align*}
			\left|\mathbb{P}(W=0)-e^{-\mathbb{E}W}\right|
			\leq b_1+b_2,
		\end{align*}
		where
		\begin{align*}
			b_1&=\sum_\alpha\sum_{\beta\in\mathcal{N}_\alpha}
			\mathbb{E}X_\alpha\,\mathbb{E}X_\beta,\qquad
			b_2=\sum_\alpha
			\sum_{\beta\in\mathcal{N}_\alpha\setminus\{\alpha\}}
			\mathbb{E}\left[X_\alpha X_\beta\right].
		\end{align*}
	\end{lemma}
	In \cite{Arratia}, the bound contains an additional term $b_3$, 
	which is zero under our independence assumption, and a factor 
	$\frac{1-e^{-\mathbb{E}W}}{\mathbb{E}W}\leq 1$.
	
	Following the probabilistic conditioning approach of
	Fristedt \cite{fristedt1993structure} and the quantitative
	local limit approach of DeSalvo and Menz
	\cite{desalvo2016robust}, we establish the following
	comparison between the probability measures
	$\mathbb{P}_N$ and $\mathbb{P}$. For a configuration, let $C$ be the number of particles at positions $x>0$ minus the number of holes at positions $x<0$, and let
	\begin{align*}
		E=\sum_{\text{particles }x>0}x+\sum_{\text{holes }x<0}|x|.
	\end{align*}
	Since $\frac{\pi_x}{1-\pi_x}=q^x$, the measure $\mathbb{P}$ gives each configuration a weight proportional to $q^{E}$. The configurations with $C=0$ are exactly the Maya diagrams of partitions, and then $E=|\lambda|$. Hence $\mathbb{P}_N(\,\cdot\,)=\mathbb{P}(\,\cdot\mid C=0,E=N)$ (see \cite[Section~2]{betea2019periodic}). Note also that $E-\frac{C}{2}\in\mathbb{Z}$.
	We establish the following estimate for arbitrary $K\geq1$.
	In its subsequent application, we take $K=2\log b$.
	
	\begin{lemma}\label{lemma-71}
		Let $K\geq1$, and let $B$ be an event that depends
		only on the particle and hole configurations at
		positions $x$ with $|x|>K\Lambda$. Then
		\begin{align*}
			\left|\mathbb{P}_N(B)-\mathbb{P}(B)\right|
			\ll\theta_N,
		\end{align*}
		where
		\begin{align*}
			\theta_N=K^2e^{-K}+\Lambda^{-\frac{1}{2}}.
		\end{align*}
		The implied constant is independent of $K$ and $B$.
	\end{lemma}
	
	\begin{proof}
		Write $C=C_0+C_1$ and $E=E_0+E_1$, where
		$(C_0,E_0)$ and $(C_1,E_1)$ denote the contributions
		from the sites $|x|\leq K\Lambda$ and
		$|x|>K\Lambda$, respectively. By independence,
		we obtain
		\begin{align*}
			\mathbb{P}_N(B)
			&=\frac{\mathbb{P}(B,C=0,E=N)}
			{\mathbb{P}(C=0,E=N)}\\
			&=\mathbb{E}\left[
			\mathbf{1}_B
			\frac{\mathbb{P}(C_0=-C_1,E_0=N-E_1
				\mid C_1,E_1)}
			{\mathbb{P}(C=0,E=N)}
			\right].
		\end{align*}
		Hence,
		\begin{align*}
			&\left|\mathbb{P}_N(B)-\mathbb{P}(B)\right|\leq\mathbb{E}\left|
			\frac{\mathbb{P}(C_0=-C_1,E_0=N-E_1
				\mid C_1,E_1)}
			{\mathbb{P}(C=0,E=N)}-1
			\right|.
		\end{align*}
		Let $\Sigma$ and $\Sigma_j$ denote the covariance
		matrices of $(C,E)$ and $(C_j,E_j)$, respectively,
		for $j=0,1$. By independence, we have
		\begin{align*}
			\Sigma=\Sigma_0+\Sigma_1.
		\end{align*}
		Moreover, writing
		\begin{align*}
			D=\begin{pmatrix}
				\Lambda^{\frac{1}{2}}&0\\
				0&\Lambda^{\frac{3}{2}}
			\end{pmatrix},
		\end{align*}
		we obtain
		\begin{align*}
			\left\|D^{-1}\Sigma_1D^{-1}\right\|
			\ll K^2e^{-K}.
		\end{align*}
		Since the eigenvalues of $D^{-1}\Sigma_0D^{-1}$
		are uniformly bounded above and away from zero,
		it follows that
		\begin{align*}
			\sqrt{\frac{\det\Sigma}{\det\Sigma_0}}
			=1+O(K^2e^{-K}).
		\end{align*}
		Let $\delta=N-\mathbb{E}(E)$. By symmetry and the midpoint
		rule applied to $f(u)=\frac{u}{e^u+1}$, whose second
		derivative is absolutely integrable on $[0,\infty)$, we obtain
		\begin{align*}
			\mathbb{E}(E)
			&=2\sum_{x\in\mathbb{N}-\frac12}
			\frac{xq^x}{1+q^x}=2\Lambda^2\int_0^\infty\frac{u}{e^u+1}\,du+O(1)\\
			&=\frac{\pi^2\Lambda^2}{6}+O(1)
			=N+O(1).
		\end{align*}
		Thus, $\delta=O(1)$, and in particular $\delta=O(\Lambda)$.
		Put
		\begin{align*}
			\boldsymbol{u}
			=\begin{pmatrix}
				-(C_1-\mathbb{E}(C_1))\\
				\delta-(E_1-\mathbb{E}(E_1))
			\end{pmatrix}.
		\end{align*}
		Applying the uniform quantitative two-dimensional
		local central limit estimates (see \cite{desalvo2016robust} and \cite[Chapter~5]{bhattacharya}) to $(C,E-\frac{C}{2})$ and
		$(C_0,E_0-\frac{C_0}{2})$, and using $\mathbb{E}(C)=0$
		and $\delta=O(\Lambda)$, we obtain
		\begin{align*}
			&\frac{\mathbb{P}(C_0=-C_1,E_0=N-E_1
				\mid C_1,E_1)}
			{\mathbb{P}(C=0,E=N)}\\
			&\quad=
			\sqrt{\frac{\det\Sigma}{\det\Sigma_0}}
			\exp\left(-\frac{1}{2}
			\boldsymbol{u}^{T}\Sigma_0^{-1}
			\boldsymbol{u}\right)
			+O\left(\Lambda^{-\frac{1}{2}}\right).
		\end{align*}
		Using the inequality $|e^{-v}-1|\leq v$ for
		$v\geq0$, we deduce that
		\begin{align*}
			\left|\mathbb{P}_N(B)-\mathbb{P}(B)\right|
			&\ll\Lambda^{-\frac{1}{2}}+K^2e^{-K}+
			\mathbb{E}\left(
			\boldsymbol{u}^{T}\Sigma_0^{-1}
			\boldsymbol{u}\right).
		\end{align*}
		By the uniform nondegeneracy of the normalized
		covariance matrix, we have
		\begin{align*}
			\mathbb{E}\left(
			\boldsymbol{u}^{T}\Sigma_0^{-1}
			\boldsymbol{u}\right)
			&\ll
			\frac{\operatorname{Var}(C_1)}{\Lambda}
			+\frac{\operatorname{Var}(E_1)}{\Lambda^3}
			+\frac{\delta^2}{\Lambda^3}.
		\end{align*}
		Since
		\begin{align*}
			\operatorname{Var}(C_1)
			&\ll\Lambda e^{-K},\quad
			\operatorname{Var}(E_1)
			\ll\Lambda^3K^2e^{-K},
		\end{align*}
		and $\delta=O(\Lambda)$, we conclude that
		\begin{align*}
			\left|\mathbb{P}_N(B)-\mathbb{P}(B)\right|
			&\ll K^2e^{-K}+\Lambda^{-\frac{1}{2}}=\theta_N.
		\end{align*}
		This completes the proof.
	\end{proof}

	\begin{proof}[\textbf{\boldmath Proof of Lemma~\ref{lemma-cstN}}]
		By Lemma~\ref{lemma-core}, it suffices to estimate the 
		difference between $\mathbb{P}_N(W=0)$ and $e^{-v_s-v_t}$.
		
		\subsection*{Step 1: Estimation under the independent model}
		
		Each edge has two endpoints. For any position $x$, there 
		are exactly four edges of length $s$ or $t$ having $x$ 
		as an endpoint, namely
		\begin{align*}
			(x-s,x),\quad (x,x+s),\quad
			(x-t,x),\quad (x,x+t).
		\end{align*}
		Now, let $\alpha=(x,x+\ell)$ with $\ell\in\{s,t\}$. 
		Since each of the two endpoints $x$ and $x+\ell$ belongs 
		to four edges, there are at most eight edges having a 
		common endpoint with $\alpha$. Let $\mathcal{N}_\alpha$ 
		be the collection of all such edges, including $\alpha$. 
		Then, in particular, $|\mathcal{N}_\alpha|\leq 9$.
		
		For any $\beta\notin\mathcal{N}_\alpha$, the edges 
		$\alpha$ and $\beta$ have no common endpoint. Moreover, 
		$X_\alpha$ depends only on the particle and hole 
		configurations at the endpoints of $\alpha$. Since 
		the particle occupancies at different positions are 
		independent under $\mathbb{P}$, it follows that 
		$X_\alpha$ is independent of the collection
		$\{X_\beta:\beta\notin\mathcal{N}_\alpha\}$.
		
		\medskip
		\noindent\textit{Estimation of $b_1$.}
		Since every edge $\beta$ has length either $s$ or $t$, 
		by Lemma~\ref{lemma-edge}, we have
		\begin{align*}
			\mathbb{E}X_\beta
			\leq \max\{2q^s,2q^t\}=2q^t,
		\end{align*}
		since $s>t$ and $0<q<1$ gives $q^s<q^t$. 
		Since $|\mathcal{N}_\alpha|\leq 9$, for each edge 
		$\alpha$, we obtain
		\begin{align*}
			\sum_{\beta\in\mathcal{N}_\alpha}
			\mathbb{E}X_\beta
			\leq 9\cdot 2q^t.
		\end{align*}
		Moreover, by Lemma~\ref{lemma-edge} and \eqref{eq-range1}, 
		we have
		\begin{align*}
			\sum_\alpha\mathbb{E}X_\alpha
			&=\mu_s+\mu_t=\frac{v_s}{1-q^s}+\frac{v_t}{1-q^t}\leq 2(v_s+v_t)\leq 8H,
		\end{align*}
		since $q^\ell\leq\frac{1}{2}$ and $v_\ell\leq 2H$ 
		for $\ell\in\{s,t\}$. Therefore, using the definition 
		of $b_1$, we obtain
		\begin{align}\label{eq-b1}
			b_1
			&=\sum_\alpha\mathbb{E}X_\alpha
			\sum_{\beta\in\mathcal{N}_\alpha}
			\mathbb{E}X_\beta\leq 9\cdot 2q^t
			\sum_\alpha\mathbb{E}X_\alpha\leq 9\cdot 2q^t\cdot 8H=144\frac{u_tH}{b\Lambda}
			\ll\frac{H^2}{\Lambda b},
		\end{align}
		where the last step follows from 
		$q^t=\frac{u_t}{b\Lambda}$ and $u_t\leq H$.
		
		\medskip
		\noindent\textit{Estimation of $b_2$.}
		Let $\alpha$ and $\beta$ be two distinct edges having 
		a common endpoint. If both edges have the same length 
		$\ell$, then, up to interchanging $\alpha$ and $\beta$, 
		they are of the form $(x,x+\ell)$ and $(x+\ell,x+2\ell)$. 
		For both edges to be present, the common position 
		$x+\ell$ must contain a particle for the first edge 
		and a hole for the second edge, which is impossible. 
		Hence, $X_\alpha X_\beta=0$. Similarly, if two edges 
		of different lengths have a common endpoint that must 
		contain a particle for one edge and a hole for the 
		other, then again $X_\alpha X_\beta=0$.
		
		Thus, the only non-zero contributions to $b_2$ come 
		from pairs of edges of lengths $t$ and $s$ having 
		either a common particle or a common hole.
		
		First, suppose that two edges have a common particle 
		at position $z$. Then the edges are of the form 
		$(z-t,z)$ and $(z-s,z)$. For both edges to be present, 
		there must be a particle at $z$ and holes at $z-t$ 
		and $z-s$. Since the particle occupancies at these 
		three distinct positions are independent under 
		$\mathbb{P}$, we have
		\begin{align*}
			\mathbb{E}\left(
			X_{(z-t,z)}X_{(z-s,z)}\right)
			=\pi_z(1-\pi_{z-t})(1-\pi_{z-s}).
		\end{align*}
		Summing over all possible positions of the common 
		particle, we define
		\begin{align*}
			S(t,s)=\sum_{z\in\mathbb{Z}+\frac{1}{2}}
			\pi_z(1-\pi_{z-t})(1-\pi_{z-s}).
		\end{align*}
		Similarly, suppose that two edges have a common hole 
		at position $x$. Then the edges are of the form 
		$(x,x+t)$ and $(x,x+s)$. For both edges to be present, 
		there must be a hole at $x$ and particles at $x+t$ 
		and $x+s$. Thus, by independence, we obtain
		\begin{align*}
			\mathbb{E}\left(
			X_{(x,x+t)}X_{(x,x+s)}\right)
			=(1-\pi_x)\pi_{x+t}\pi_{x+s}.
		\end{align*}
		Replacing $x$ by $-z$ and using the identity 
		$\pi_{-z}=1-\pi_z$, we obtain
		\begin{align*}
			\sum_x(1-\pi_x)\pi_{x+t}\pi_{x+s}
			&=\sum_z(1-\pi_{-z})\pi_{-z+t}\pi_{-z+s}=\sum_z\pi_z(1-\pi_{z-t})(1-\pi_{z-s})=S(t,s).
		\end{align*}
		Hence, the contributions from pairs of edges having 
		a common particle and those having a common hole are 
		both equal to $S(t,s)$. Moreover, by the definition 
		of $b_2$, each pair of distinct edges is counted 
		twice, once as $(\alpha,\beta)$ and once as 
		$(\beta,\alpha)$. Therefore, we obtain
		\begin{align}\label{eq-b2a}
			b_2=2S(t,s)+2S(t,s)=4S(t,s).
		\end{align}
		Now, we estimate $S(t,s)$ by dividing the range of $z$ 
		into four parts. From \eqref{eq-pi}, we observe that
		\begin{align*}
			\pi_z\leq\min\{1,q^z\},\qquad
			1-\pi_z\leq\min\{1,q^{-z}\}.
		\end{align*}
		First, for $z\leq 0$, we have $z-t<0$ and $z-s<0$. 
		Using $\pi_z\leq 1$, $1-\pi_{z-t}\leq q^{t-z}$ 
		and $1-\pi_{z-s}\leq q^{s-z}$, we obtain
		\begin{align*}
			\pi_z(1-\pi_{z-t})(1-\pi_{z-s})
			&\leq q^{t-z}q^{s-z}=q^{t+s}q^{-2z}.
		\end{align*}
		Recall that $z\in\mathbb{Z}-\frac{1}{2}$. Hence, we obtain
		\begin{align*}
			\sum_{z\leq 0}
			\pi_z(1-\pi_{z-t})(1-\pi_{z-s})
			&\leq q^{t+s}\sum_{z\leq 0}q^{-2z}=\frac{q^{t+s+1}}{1-q^2}\leq\frac{q^{t+s}}{1-q}.
		\end{align*}
		Next, for $0<z\leq t$, we have $z-t\leq 0$ and 
		$z-s<0$. Using $\pi_z\leq q^z$, 
		$1-\pi_{z-t}\leq q^{t-z}$ and 
		$1-\pi_{z-s}\leq q^{s-z}$, we obtain
		\begin{align*}
			\pi_z(1-\pi_{z-t})(1-\pi_{z-s})
			\leq q^zq^{t-z}q^{s-z}
			=q^sq^{t-z}.
		\end{align*}
		Hence,
		\begin{align*}
			\sum_{0<z\leq t}
			\pi_z(1-\pi_{z-t})(1-\pi_{z-s})
			&\leq q^s\sum_{0<z\leq t}q^{t-z}=q^s\frac{q^{\frac{1}{2}}(1-q^t)}{1-q}\leq\frac{q^s}{1-q}.
		\end{align*}
		For $t<z\leq s$, we have $z-t>0$ and $z-s\leq 0$. 
		Using $\pi_z\leq q^z$, $1-\pi_{z-t}\leq 1$ and 
		$1-\pi_{z-s}\leq q^{s-z}$, we obtain
		\begin{align*}
			\pi_z(1-\pi_{z-t})(1-\pi_{z-s})
			\leq q^zq^{s-z}=q^s.
		\end{align*}
		Since there are exactly $s-t$ positions in 
		$\mathbb{Z}+\frac{1}{2}$ satisfying $t<z\leq s$, 
		we obtain
		\begin{align*}
			\sum_{t<z\leq s}
			\pi_z(1-\pi_{z-t})(1-\pi_{z-s})
			\leq (s-t)q^s.
		\end{align*}
		Finally, for $z>s$, using $\pi_z\leq q^z$, 
		$1-\pi_{z-t}\leq 1$ and $1-\pi_{z-s}\leq 1$, 
		we obtain
		\begin{align*}
			\pi_z(1-\pi_{z-t})(1-\pi_{z-s})
			\leq q^z.
		\end{align*}
		Hence,
		\begin{align*}
			\sum_{z>s}
			\pi_z(1-\pi_{z-t})(1-\pi_{z-s})
			&\leq\sum_{z>s}q^z=\frac{q^{s+\frac{1}{2}}}{1-q}\leq\frac{q^s}{1-q}.
		\end{align*}
		Combining the above four estimates, we obtain
		\begin{align*}
			S(t,s)
			&\leq\frac{q^{t+s}}{1-q}
			+\frac{2q^s}{1-q}+(s-t)q^s\leq q^s\left(\frac{3}{1-q}+s-t\right)\leq q^s(6\Lambda+s-t),
		\end{align*}
		where the second inequality follows from $q^t\leq 1$, 
		and the last inequality follows from 
		$\frac{1}{1-q}\leq 2\Lambda$ by \eqref{eq-range1}.

		Now, by the definitions of $u_t$, $u_s$ and $q$, 
		we have
		\begin{align*}
			\frac{u_t}{u_s}
			=\frac{b\Lambda q^t}{b\Lambda q^s}
			=q^{t-s}
			=e^{\frac{s-t}{\Lambda}}.
		\end{align*}
		Taking logarithms on both sides, we obtain $ s-t=\Lambda\log\frac{u_t}{u_s}.$
		Also, since $u_s=b\Lambda q^s$, we have $\Lambda q^s=\frac{u_s}{b}.$
		Therefore, substituting the above estimates in \eqref{eq-b2a}, we obtain
		\begin{align}\label{eq-b2}
			b_2
			&\leq 4\frac{u_s}{b}
			\left(6+\log\frac{u_t}{u_s}\right)\ll\frac{u_s}{b}
			\left(1+\log\frac{u_t}{u_s}\right),
		\end{align}
		where the last step follows from the fact that $u_t>u_s$.
		
		Since Lemma~\ref{lemma-CS} holds for a finite collection 
		of indicator random variables, we first apply it to the 
		edges $(x,x+\ell)$ with $|x|<M$ and $\ell\in\{s,t\}$. 
		Let
		\begin{align*}
			W_M=\sum_{\substack{|x|<M\\ \ell\in\{s,t\}}}
			X_{(x,x+\ell)}.
		\end{align*}
		Then, by Lemma~\ref{lemma-CS}, we have
		\begin{align*}
			\left|\mathbb{P}(W_M=0)-e^{-\mathbb{E}W_M}\right|
			\leq b_{1,M}+b_{2,M},
		\end{align*}
		where $b_{1,M}$ and $b_{2,M}$ denote the corresponding 
		terms obtained by restricting the sums defining $b_1$ 
		and $b_2$ to these edges. Since all the summands in 
		$b_1$ and $b_2$ are non-negative, we have
		\begin{align*}
			b_{1,M}\leq b_1,\qquad b_{2,M}\leq b_2.
		\end{align*}
		Now, as $M\to\infty$, we have $W_M\uparrow W$. 
		Moreover, since $\mathbb{E}W=\mu_s+\mu_t<\infty$, 
		$W$ is finite almost surely. Thus, by the monotone 
		convergence theorem,
		\begin{align*}
			\lim_{M\to\infty}\mathbb{E}W_M=\mathbb{E}W.
		\end{align*}
		Also, since the events $\{W_M=0\}$ decrease to 
		$\{W=0\}$ as $M\to\infty$, we have
		\begin{align*}
			\lim_{M\to\infty}\mathbb{P}(W_M=0)
			=\mathbb{P}(W=0).
		\end{align*}
		Therefore, letting $M\to\infty$, we obtain
		\begin{align*}
			\left|\mathbb{P}(W=0)-e^{-\mathbb{E}W}\right|
			\leq b_1+b_2,
		\end{align*}
		where $b_1$ and $b_2$ satisfy the upper bounds given 
		in \eqref{eq-b1} and \eqref{eq-b2}, respectively. The same argument applies to any subcollection of 
		edges, with the same upper bounds for $b_1$ and $b_2$, 
		since restricting the collection of edges cannot 
		increase either of these terms.
		\subsection*{Step 2: Removing the edges in the central region}
		Let $W'$ be the sum of $X_\alpha$ over all edges
		$\alpha=(x,x+\ell)$ with $\ell\in\{s,t\}$ satisfying
		\begin{align*}
			|x|>K\Lambda,\qquad |x+\ell|>K\Lambda.
		\end{align*}
		In other words, $W'$ counts the present edges with both
		endpoints outside the region $|x|\leq K\Lambda$.
		Thus, the event $\{W'=0\}$ depends only on the particle
		and hole configurations at positions $x$ satisfying
		$|x|>K\Lambda$.
		
		Now, $W-W'$ counts the present edges having at least 
		one endpoint in the region $|x|\leq K\Lambda$. For a 
		fixed length $\ell\in\{s,t\}$, each position $x$ in 
		this region is an endpoint of exactly two edges, namely
		$(x-\ell,x)$ and $(x,x+\ell)$. Since the number of 
		positions in $\mathbb{Z}+\frac{1}{2}$ satisfying 
		$|x|\leq K\Lambda$ is at most $2K\Lambda+1$, the total 
		number of such edges of length $\ell$ is at most
		\begin{align*}
			2(2K\Lambda+1)\leq 6K\Lambda,
		\end{align*}
		for sufficiently large $N$.
		
		Moreover, by Lemmas~\ref{lemma-edge} 
		and~\ref{lemma-edgeN}, for each edge $\alpha$ of 
		length $\ell$, we have
		\begin{align*}
			\mathbb{E}X_\alpha\leq 2q^\ell
			\qquad\text{and}\qquad
			\mathbb{E}_NX_\alpha
			=\mathbb{P}_N(X_\alpha=1)\leq 2q^\ell.
		\end{align*}
		For $\ell\in\{s,t\}$, let $B_\ell$ denote the family of edges of length $\ell$ having at least one endpoint in the region $|x|\leq K\Lambda$. Then $|B_\ell|\le 6K\Lambda$. So
		\begin{align*}
			W-W'=\sum_{\alpha \in B_s}X_{\alpha}+ \sum_{\alpha \in B_t}X_{\alpha}.  
		\end{align*}
		Taking expectations under the independent measure $\mathbb{P}$, we obtain
		\begin{align}\label{eq-strip}
			E(W-W')&=  \sum_{\alpha \in B_s} \mathbb{E}X_{\alpha}+ \sum_{\alpha \in B_t} \mathbb{E}X_{\alpha} \le  2q^{s}\sum_{\alpha \in B_s}1+ 2q^{t}\sum_{\alpha \in B_t}1 \nonumber\\
			&\le 12K\Lambda(q^s+q^t)=\frac{12K(u_s+u_t)}{b}.
		\end{align}
		Similarly, under 
		the probability measure $\mathbb{P}_N$, we obtain
		\begin{align}\label{eq-strip1}
			\mathbb{E}_N(W-W')=\sum_{\alpha \in B_s} \mathbb{E}_NX_{\alpha}+ \sum_{\alpha \in B_t} \mathbb{E}_NX_{\alpha}
			\le \frac{12K(u_s+u_t)}{b}.
		\end{align}
		
		\subsection*{Step 3: Combining the estimates}
		By the triangle inequality, we have
		\begin{align*}
			\left|\mathbb{P}_N(W=0)-e^{-v_s-v_t}\right|&\leq
			\left|\mathbb{P}_N(W=0)-\mathbb{P}_N(W'=0)\right|+
			\left|\mathbb{P}_N(W'=0)-\mathbb{P}(W'=0)\right|\\
			&+
			\left|\mathbb{P}(W'=0)-e^{-\mathbb{E}W'}\right|+
			\left|e^{-\mathbb{E}W'}-e^{-\mathbb{E}W}\right|+
			\left|e^{-\mathbb{E}W}-e^{-v_s-v_t}\right|.
		\end{align*}
		We estimate each of the above terms separately.\\
		\noindent
		(a) Since $W\geq W'$, we have
		$\{W=0\}\subseteq\{W'=0\}$. Hence,
		\begin{align*}
			\mathbb{P}_N(W'=0)-\mathbb{P}_N(W=0)
			&=\mathbb{P}_N(W'=0,W>0)=\mathbb{P}_N(W'=0,W-W'\geq 1)\\
			&\leq\mathbb{P}_N(W-W'\geq 1).
		\end{align*}
		Since $W-W'$ is a non-negative integer-valued random 
		variable, by Markov's inequality, we obtain
		\begin{align*}
			\mathbb{P}_N(W-W'\geq 1)
			\leq\mathbb{E}_N(W-W').
		\end{align*}
		Therefore, combining the above inequalities and using 
		\eqref{eq-strip1}, we obtain
		\begin{align*}
			0&\leq\mathbb{P}_N(W'=0)-\mathbb{P}_N(W=0)\leq\mathbb{E}_N(W-W')\ll\frac{K(u_s+u_t)}{b}.
		\end{align*}
		(b) By the definition of $W'$, every edge counted 
		in $W'$ has both endpoints outside the region 
		$|x|\leq K\Lambda$. Hence, the event $\{W'=0\}$ depends 
		only on the particle and hole configurations at positions 
		$x$ satisfying $|x|>K\Lambda$. Therefore, applying 
		Lemma~\ref{lemma-71} with $B=\{W'=0\}$, we obtain
		\begin{align*}
			\left|\mathbb{P}_N(W'=0)-\mathbb{P}(W'=0)\right|
			\ll\theta_N.
		\end{align*}
		(c) Since $W'$ is obtained by restricting the 
		sum defining $W$ to the edges having both endpoints 
		outside the region $|x|\leq K\Lambda$, the corresponding 
		terms in the Chen--Stein bound are no larger than 
		$b_1$ and $b_2$, respectively. Therefore, applying 
		the argument in Step 1 to this collection of edges, 
		we obtain
		\begin{align*}
			\left|\mathbb{P}(W'=0)-e^{-\mathbb{E}W'}\right|
			\leq b_1+b_2,
		\end{align*}
		where the upper bounds for $b_1$ and $b_2$ are given 
		in \eqref{eq-b1} and \eqref{eq-b2}, respectively.\\
		(d) By the mean value theorem, for any $x,y\geq 0$, 
		we have
		\begin{align*}
			|e^{-x}-e^{-y}|\leq |x-y|.
		\end{align*}
		Since $W\geq W'$, we have 
		$\mathbb{E}W\geq\mathbb{E}W'$. Therefore, using the 
		above inequality and \eqref{eq-strip}, we obtain
		\begin{align*}
			\left|e^{-\mathbb{E}W'}-e^{-\mathbb{E}W}\right|
			&\leq\left|\mathbb{E}W'-\mathbb{E}W\right|=\mathbb{E}W-\mathbb{E}W'=\mathbb{E}(W-W')\leq\frac{12K(u_s+u_t)}{b}\ll\frac{K(u_s+u_t)}{b}.
		\end{align*}
		(e) By Lemma~\ref{lemma-edge}, for each 
		$\ell\in\{s,t\}$, we have $\mu_\ell=\frac{v_\ell}{1-q^\ell}.$
		Since $q^\ell\leq\frac{1}{2}$, we obtain
		\begin{align*}
			0\leq\mu_\ell-v_\ell
			&=\frac{v_\ell}{1-q^\ell}-v_\ell=\frac{v_\ell q^\ell}{1-q^\ell}\leq 2v_\ell q^\ell.
		\end{align*}
		Moreover, by \eqref{eq-range1}, we have $v_\ell\leq 2H$ 
		and $q^\ell=\frac{u_\ell}{b\Lambda}
		\leq\frac{H}{b\Lambda}.$
		Hence,
		\begin{align*}
			0\leq\mu_\ell-v_\ell
			\leq 2\cdot 2H\cdot\frac{H}{b\Lambda}
			=\frac{4H^2}{b\Lambda}.
		\end{align*}
		Now, using $\mathbb{E}W=\mu_s+\mu_t$ and the inequality 
		$|e^{-x}-e^{-y}|\leq|x-y|$ for $x,y\geq 0$, we obtain
		\begin{align*}
			\left|e^{-\mathbb{E}W}-e^{-v_s-v_t}\right|
			&=\left|e^{-\mu_s-\mu_t}-e^{-v_s-v_t}\right|\leq\left|(\mu_s-v_s)+(\mu_t-v_t)\right|\\
			&=(\mu_s-v_s)+(\mu_t-v_t)\leq\frac{8H^2}{b\Lambda}\ll\frac{H^2}{\Lambda b}.
		\end{align*}
		Combining the estimates in (a)--(e) and using 
		\eqref{eq-b1} and \eqref{eq-b2}, we obtain
		\begin{align*}
			\left|\mathbb{P}_N(W=0)-e^{-v_s-v_t}\right|
			&\ll \theta_N+\frac{K(u_s+u_t)}{b}
			+b_1+b_2+\frac{H^2}{\Lambda b}\\
			&\ll \theta_N+\frac{K(u_s+u_t)}{b}
			+\frac{u_s}{b}
			\left(1+\log\frac{u_t}{u_s}\right)
			+\frac{H^2}{\Lambda b}.
		\end{align*}
		Finally, by Lemma~\ref{lemma-core}, we have
		\begin{align*}
			\mathbb{P}_N(W=0)=\frac{c_{s,t}(N)}{p(N)}.
		\end{align*}
		Substituting this identity into the above estimate, 
		we obtain \eqref{eq-cst}, since $K=2\log b$, $H=7\log b$, and $u_s\log\frac{u_t}{u_s}\leq u_t$. This completes the proof.
	\end{proof}
	
	\section{Proof of Theorem~\ref{thm-typeI3}}\label{sec-ZIN}
	In this section, we prove the main results concerning Type-I zeros.
	Before proceeding to the proofs of these results, we first establish a lemma and a proposition.
	\begin{lemma}\label{lemma-pt}
		Let $C>0$ and $A>1$ be fixed constants. Suppose that
		\begin{align*}
			\Lambda(\log\Lambda-C)\leq t\leq A\Lambda\log\Lambda.
		\end{align*}
		Then, uniformly in this range of $t$, we have
		\begin{align*}
			p_t(N-t)=p(N)q^t\exp\left(-\Lambda q^t\right)
			\left(1+O\left(\frac{(\log N)^2}{\sqrt{N}}\right)\right),
		\end{align*}
		where the implied constant may depend on $A$ and $C$.
	\end{lemma}
	
	\begin{proof}
		By the generating function for $p_t(m)$, we have
		\begin{align*}
			\sum_{m=0}^{\infty}p_t(m)x^m
			&=\prod_{\ell=1}^{t}(1-x^\ell)^{-1}=\prod_{\ell=1}^{\infty}(1-x^\ell)^{-1}
			\prod_{\ell=t+1}^{\infty}(1-x^\ell)\\
			&=\left(\sum_{m=0}^{\infty}p(m)x^m\right)
			\left(\sum_{k=0}^{\infty}(-1)^k
			\sum_{t<\ell_1<\cdots<\ell_k}
			x^{\ell_1+\cdots+\ell_k}\right)\\
			&=\sum_{k=0}^{\infty}(-1)^k
			\sum_{t<\ell_1<\cdots<\ell_k}
			\sum_{m=0}^{\infty}
			p(m)x^{m+\ell_1+\cdots+\ell_k}.
		\end{align*}
		Comparing the coefficients of $x^{N-t}$, we obtain
		\begin{align}\label{eq-pt-inclusion}
			p_t(N-t)
			=\sum_{k=0}^{\infty}(-1)^k
			\sum_{t<\ell_1<\cdots<\ell_k}
			p(N-t-\ell_1-\cdots-\ell_k),
		\end{align}
		where $p(m)=0$ for $m<0$.
		By (\ref{eq-hardy}), uniformly for
		$0\leq s\leq\frac{N}{2}$, we obtain
		\begin{align*}
			\frac{p(N-s)}{p(N)}
			=\frac{N}{N-s}
			\exp\left(\frac{2\pi}{\sqrt{6}}
			\left(\sqrt{N-s}-\sqrt{N}\right)\right)
			\left(1+O\left(N^{-\frac{1}{2}}\right)\right).
		\end{align*}
		Using the identity
		\begin{align*}
			\sqrt{N-s}-\sqrt{N}
			=-\frac{s}{2\sqrt{N}}
			-\frac{s^2}
			{2\sqrt{N}\left(\sqrt{N}+\sqrt{N-s}\right)^2},
		\end{align*}
		and recalling that
		$q=\exp\left(-\frac{\pi}{\sqrt{6N}}\right)$,
		we deduce that
		\begin{align*}
			\frac{p(N-s)}{p(N)}
			&=q^s\frac{N}{N-s}
			\exp\left(
			-\frac{\frac{2\pi}{\sqrt{6}}s^2}
			{2\sqrt{N}\left(\sqrt{N}+\sqrt{N-s}\right)^2}
			\right)
			\left(1+O\left(N^{-\frac{1}{2}}\right)\right).
		\end{align*}
		Since $\frac{N}{N-s}=1+O\left(\frac{s}{N}\right)$
		and $|e^{-u}-1|\leq u$ for $u\geq 0$, we obtain
		\begin{align}\label{eq-partition-ratio}
			\frac{p(N-s)}{p(N)}
			=q^s\left(1+O\left(
			\frac{1}{\sqrt{N}}+\frac{s}{N}
			+\frac{s^2}{N^{\frac{3}{2}}}\right)\right),
		\end{align}
		uniformly for $0\leq s\leq\frac{N}{2}$.
		
		Let $s=t+\ell_1+\cdots+\ell_k$.
		Since $t\geq\Lambda(\log\Lambda-C)$, we have
		$\Lambda q^t=O(1)$. Hence, using the inequality $1+x\leq e^x$, we get
		\begin{align}\label{eq-sum0}
			\prod_{\ell>t}(1+q^\ell)
			&\leq\exp\left(\sum_{\ell>t}q^\ell\right)=\exp\left(\frac{q^{t+1}}{1-q}\right)
			=O(1).
		\end{align}
		Moreover, using $q^t=O(\Lambda^{-1})$,
		$(1-q)^{-1}=O(\Lambda)$ and
		$t=O(\Lambda\log\Lambda)$, we obtain
		\begin{align}\label{eq-sum1}
			\sum_{\ell>t}\ell q^\ell
			&=q^t\sum_{j=1}^{\infty}(t+j)q^j=q^t\left(\frac{tq}{1-q}
			+\frac{q}{(1-q)^2}\right)
			=O(\Lambda\log\Lambda),\\
			\notag
			\sum_{\ell>t}\ell^2q^\ell
			&=q^t\sum_{j=1}^{\infty}(t+j)^2q^j=q^t\left(\frac{t^2q}{1-q}
			+\frac{2tq}{(1-q)^2}
			+\frac{q(1+q)}{(1-q)^3}\right)
			=O\left(\Lambda^2(\log\Lambda)^2\right).
		\end{align}
		From (\ref{eq-sum0}), we obtain the following estimate:
		\begin{align}\label{eq-sum2}
			\notag
			\sum_{k=0}^{\infty}
			\sum_{t<\ell_1<\cdots<\ell_k}q^s
			&=q^t\sum_{k=0}^{\infty}
			\sum_{t<\ell_1<\cdots<\ell_k}
			q^{\ell_1+\cdots+\ell_k}\\
			&=q^t\left(1+\sum_{\ell_1>t}q^{\ell_1}
			+\sum_{t<\ell_1<\ell_2}q^{\ell_1+\ell_2}
			+\cdots\right)=q^t\prod_{\ell>t}(1+q^\ell)=O(q^t).
		\end{align}
		Using $s=t+\ell_1+\cdots+\ell_k$, we obtain
		\begin{align*}
			\sum_{k=0}^{\infty}
			\sum_{t<\ell_1<\cdots<\ell_k}sq^s
			&=q^t\sum_{k=0}^{\infty}
			\sum_{t<\ell_1<\cdots<\ell_k}
			(t+\ell_1+\cdots+\ell_k)
			q^{\ell_1+\cdots+\ell_k}\\
			&=tq^t\prod_{\ell>t}(1+q^\ell)
			+q^t\sum_{k=1}^{\infty}
			\sum_{t<\ell_1<\cdots<\ell_k}
			(\ell_1+\cdots+\ell_k)
			q^{\ell_1+\cdots+\ell_k}.
		\end{align*}
		For each fixed integer $\ell>t$, collecting the contributions
		from all finite subsets containing $\ell$, we obtain
		\begin{align*}
			&\sum_{k=1}^{\infty}
			\sum_{t<\ell_1<\cdots<\ell_k}
			(\ell_1+\cdots+\ell_k)
			q^{\ell_1+\cdots+\ell_k}=\sum_{\ell>t}\ell q^\ell
			\prod_{\substack{j>t\\j\neq\ell}}(1+q^j).
		\end{align*}
		Since $ \prod_{\substack{j>t\\j\neq\ell}}(1+q^j)
		\leq\prod_{j>t}(1+q^j),$ using \eqref{eq-sum0} and \eqref{eq-sum1}, we obtain
		\begin{align}\label{eq-sum3}
			\notag
			\sum_{k=0}^{\infty}
			\sum_{t<\ell_1<\cdots<\ell_k}sq^s
			&\leq q^t\prod_{\ell>t}(1+q^\ell)
			\left(t+\sum_{\ell>t}\ell q^\ell\right)=O\left(q^t(t+\Lambda\log\Lambda)\right)\\
			&=O(q^t\Lambda\log\Lambda)=O(q^t\sqrt{N}\log N).
		\end{align}
		Proceeding similarly and using \eqref{eq-sum0} and \eqref{eq-sum1},
		we obtain
		\begin{align}\label{eq-sum4}
			\sum_{k=0}^{\infty}
			\sum_{t<\ell_1<\cdots<\ell_k}s^2q^s
			&=O\left(q^tN(\log N)^2\right).
		\end{align}
		Indeed, the above estimate follows by expanding
		\begin{align*}
			s^2=t^2+2t\sum_{j=1}^{k}\ell_j
			+\sum_{j=1}^{k}\ell_j^2
			+2\sum_{1\leq i<j\leq k}\ell_i\ell_j
		\end{align*}
		and estimating each term separately.
		
		Therefore, combining \eqref{eq-sum2}, \eqref{eq-sum3}, and
		\eqref{eq-sum4}, we find that the total error arising from
		\eqref{eq-partition-ratio} for $s\leq\frac{N}{2}$ is bounded by
		\begin{align*}
			&\sum_{k=0}^{\infty}
			\sum_{\substack{t<\ell_1<\cdots<\ell_k\\
					s\leq\frac{N}{2}}}
			q^s O\left(\frac{1}{\sqrt{N}}+\frac{s}{N}
			+\frac{s^2}{N^{\frac{3}{2}}}\right)=O\left(q^t\frac{(\log N)^2}{\sqrt{N}}\right).
		\end{align*}
		Next, we estimate the contribution from
		$s>\frac{N}{2}$. Let
		$\delta=\frac{1}{\Lambda\log\Lambda}$.
		Since $t=O(\Lambda\log\Lambda)$ and
		$\Lambda q^t=O(1)$, we have
		\begin{align*}
			\sum_{\ell>t}q^\ell e^{\delta\ell}
			=\frac{(qe^\delta)^{t+1}}{1-qe^\delta}=O\left(\Lambda q^t e^{\delta t}\right)
			=O(1).
		\end{align*}
		Since $s>\frac{N}{2}$ and $\delta>0$, we have $q^s=e^{-\delta s}(qe^\delta)^s
		\leq e^{-\frac{\delta N}{2}}(qe^\delta)^s.$
		Hence, extending the summation over all possible values
		of $s$ and using $s=t+\ell_1+\cdots+\ell_k$, we obtain
		\begin{align*}
			\sum_{k=0}^{\infty}
			\sum_{\substack{t<\ell_1<\cdots<\ell_k\\
					s>\frac{N}{2}}}q^s
			&\leq e^{-\frac{\delta N}{2}}
			\sum_{k=0}^{\infty}
			\sum_{\substack{t<\ell_1<\cdots<\ell_k\\
					s>\frac{N}{2}}}(qe^\delta)^s\leq e^{-\frac{\delta N}{2}}
			\sum_{k=0}^{\infty}
			\sum_{t<\ell_1<\cdots<\ell_k}(qe^\delta)^s\\
			&=e^{-\frac{\delta N}{2}}(qe^\delta)^t
			\sum_{k=0}^{\infty}
			\sum_{t<\ell_1<\cdots<\ell_k}
			(qe^\delta)^{\ell_1+\cdots+\ell_k}=e^{-\frac{\delta N}{2}}q^te^{\delta t}
			\prod_{\ell>t}(1+q^\ell e^{\delta\ell}).
		\end{align*}
		Moreover, since $t=O(\Lambda\log\Lambda)$, we have $ e^{\delta t}
		=\exp\left(\frac{t}{\Lambda\log\Lambda}\right)
		=O(1).$
		Proceeding as in \eqref{eq-sum2} with $q$ replaced by
		$qe^\delta$, we obtain
		\begin{align*}
			\prod_{\ell>t}(1+q^\ell e^{\delta\ell})
			&\leq\exp\left(\sum_{\ell>t}q^\ell e^{\delta\ell}\right)
			=\exp\left(\frac{(qe^\delta)^{t+1}}{1-qe^\delta}\right)
			=O(1).
		\end{align*}
		Hence, combining the above estimates, we obtain
		\begin{align*}
			\sum_{k=0}^{\infty}
			\sum_{\substack{t<\ell_1<\cdots<\ell_k\\
					s>\frac{N}{2}}}q^s
			&\leq e^{-\frac{\delta N}{2}}q^te^{\delta t}
			\prod_{\ell>t}(1+q^\ell e^{\delta\ell})=O\left(q^te^{-\frac{\delta N}{2}}\right)=O\left(q^t\exp\left(
			-\frac{N}{2\Lambda\log\Lambda}\right)\right).
		\end{align*}
		Furthermore, by (\ref{eq-hardy}), we have $\frac{p(N-s)}{p(N)}\ll Nq^s$ for $0\leq s\leq N$. Thus, the contribution from
		$s>\frac{N}{2}$ is
		\begin{align*}
			O\left(Nq^t\exp\left(
			-\frac{N}{2\Lambda\log\Lambda}\right)\right)
			=O(q^tN^{-2}).
		\end{align*}
		Combining the above estimates with
		\eqref{eq-pt-inclusion} and
		\eqref{eq-partition-ratio}, we deduce that
		\begin{align}
			\frac{p_t(N-t)}{p(N)}
			&=q^t\sum_{k=0}^{\infty}(-1)^k
			\sum_{t<\ell_1<\cdots<\ell_k}
			q^{\ell_1+\cdots+\ell_k}
			+O\left(q^t\frac{(\log N)^2}{\sqrt{N}}\right)
			\nonumber\\
			&=q^t\prod_{\ell>t}(1-q^\ell)
			+O\left(q^t\frac{(\log N)^2}{\sqrt{N}}\right).
			\label{eq-pt-product}
		\end{align}
		Since $q^t=O(\Lambda^{-1})$, we obtain
		\begin{align*}
			\log\prod_{\ell>t}(1-q^\ell)
			&=\sum_{\ell>t}\log(1-q^\ell)=-\sum_{\ell>t}q^\ell
			+O\left(\sum_{\ell>t}q^{2\ell}\right)=-\frac{q^{t+1}}{1-q}
			+O\left(\frac{q^{2(t+1)}}{1-q^2}\right).
		\end{align*}
		Using
		\begin{align*}
			\frac{q}{1-q}=\Lambda+O(1) \quad\text{and}\quad \frac{q^{2(t+1)}}{1-q^2}
			=O(\Lambda q^{2t})=O(\Lambda^{-1}),
		\end{align*}
		we deduce that
		\begin{align*}
			\log\prod_{\ell>t}(1-q^\ell)
			=-\Lambda q^t+O(\Lambda^{-1}).
		\end{align*}
		Therefore,
		\begin{align}\label{eq-pt-product-estimate}
			\prod_{\ell>t}(1-q^\ell)
			&=\exp(-\Lambda q^t)
			\left(1+O(\Lambda^{-1})\right)=\exp(-\Lambda q^t)
			\left(1+O\left(N^{-\frac{1}{2}}\right)\right).
		\end{align}
		Substituting \eqref{eq-pt-product-estimate}
		in \eqref{eq-pt-product}, we obtain
		\begin{align*}
			\frac{p_t(N-t)}{p(N)}
			&=q^t\exp(-\Lambda q^t)
			\left(1+O\left(N^{-\frac{1}{2}}\right)\right)
			+O\left(q^t\frac{(\log N)^2}{\sqrt{N}}\right).
		\end{align*}
		Since $\Lambda q^t=O(1)$, the factor
		$\exp(-\Lambda q^t)$ is bounded away from zero.
		Hence,
		\begin{align*}
			p_t(N-t)=p(N)q^t\exp\left(-\Lambda q^t\right)
			\left(1+O\left(\frac{(\log N)^2}{\sqrt{N}}\right)\right).
		\end{align*}
		This completes the proof.
	\end{proof}
	\begin{proposition}\label{prop-ZI}
		As $N\to \infty$, we have
		\begin{align*}
			\frac{Z_I(N)}{p(N)^{2}}=I_N+O\left(\frac{\log N}{\sqrt{N}}\right),
		\end{align*}
		where 
		\begin{align}\label{eq-IN}
			I_N=\int_{0}^{1}\exp\left(-y\left(\log \frac{\sqrt{6N}}{\pi}+1-\log y\right)\right)dy.
		\end{align}  
	\end{proposition}
	\begin{proof}
		Recall $\Lambda=\frac{\sqrt{6N}}{\pi}$, 
		$q=\exp\left(-\frac{\pi}{\sqrt{6N}}\right)$, 
		and $b=\log\Lambda$.
		By (\ref{eq-ZIE}), we have
		\begin{equation} \label{eq-pf11}
			Z_I(N) =\sum_{t=1}^{N} c_t(N)\, p_t(N - t).  
		\end{equation} 
		Let $M_0=\lceil\Lambda b\rceil$ and $H_0=\lfloor 2\Lambda \log N\rfloor$. 
		We split the sum in \eqref{eq-pf11} into three ranges: 
		$t<M_0$, $M_0\le t\le H_0$, and $t>H_0$.
		
		\begin{case}
			\textbf{\boldmath $t<M_0$.} 
		\end{case}
		For $4\le t<M_0$, we have 
		$c_t(N)\le c_{M_0}(N)\ll \frac{p(N)}{\sqrt{N}}$, since $c_t(N)$ is increasing in $t\geq 4$ (Stanton's conjecture, see \cite{tyler2026asymptotics}). Also, $\sum_{t=1}^{N}p_t(N-t)=p(N)$. 
		Thus, the contribution from the range $4\le t<M_0$ 
		is $O\left(\frac{p(N)^2}{\sqrt{N}}\right)$. For $t\le 3$, we have $c_1(N)=0$, $c_2(N)\le 1$ and $c_3(N)\ll N^{\epsilon}$, so these terms contribute $O\left(N^{\epsilon}p(N)\right)$.
		\begin{case}
			\textbf{\boldmath $t>H_0$.} 
		\end{case}
		We use the trivial bounds $c_t(N)\le p(N)$ and $p_t(N-t)\le p(N-t)$. By (\ref{eq-hardy}), we have $\frac{p(N-t)}{p(N)}\ll q^t$ for $t\le\frac{N}{2}$ and $\frac{p(N-t)}{p(N)}\ll Nq^t$ for $t>\frac{N}{2}$. Hence,
		\begin{equation*}
			\frac{1}{p(N)^2}\sum_{t>H_0}c_t(N)p_t(N-t)\le\sum_{t>H_0}\frac{p(N-t)}{p(N)}\ll\Lambda q^{H_0}+N^2q^{\frac{N}{2}}\ll\Lambda \exp({-2\log N})\ll N^{-3/2}.
		\end{equation*}
		\begin{case}
			\textbf{\boldmath  The main range $M_0\le t\le H_0$.} 
		\end{case}
		By Proposition~3.7$(iv)$ of \cite{barman1}, which applies since $M_0\le t\le H_0$, we have 
		\begin{align*}
			c_t(N)=p(N)\exp\left(-tq^{t}\right)\left(1+O\left(\frac{(\log N)^{2}}{\sqrt{N}}\right)\right).
		\end{align*}
		Also from Lemma~\ref{lemma-pt}, we have
		\begin{align*}
			p_t(N-t)=p(N)q^{t}\exp\left(-\Lambda q^{t}\right) \left(1+O\left(\frac{(\log N)^{2}}{\sqrt{N}}\right)\right).  
		\end{align*}
		Hence,
		\begin{align*}
			\sum_{M_0\le t\le H_0}c_t(N)p_t(N-t)=p(N)^{2}\left(1+O\left(\frac{(\log N)^{2}}{\sqrt{N}}\right)\right)\sum_{M_0\le t\le H_0}  g(t),
		\end{align*}
		where $g(t)=q^{t}\exp(-(t+\Lambda)q^{t}).$
		The function $g$ first increases and then decreases on 
		$[\Lambda b,\infty)$, since
		\begin{align*}
			\frac{d}{dt}\log g(t)=\frac{tq^t-1}{\Lambda}
		\end{align*}
		changes sign exactly once on this interval. Moreover, at the 
		maximum point, we have $tq^t=1$, so that
		$q^t=\frac{1}{t}\ll\frac{1}{\Lambda b}$.
		Thus, the maximum value of $g$ is 
		$O\left(\frac{1}{\Lambda b}\right)$.
		Hence, using the above monotonicity property and the negligible 
		contribution of the tail beyond $H_0$, we obtain
		\begin{equation*}
			\sum_{M_0\le t\le H_0}g(t)
			=\int_{\Lambda b}^{\infty}g(t)\,dt
			+O\left(\frac{1}{\Lambda b}\right).
		\end{equation*}
		Substitute $y=\Lambda q^{t}$, then $t=\Lambda(b-\log y)$, we obtain
		\begin{align*}
			\int_{\Lambda b}^{\infty}g(t)\,dt
			=\int_{0}^{1} \exp\left(-y(b+1-\log y)\right)dy =I_N.
		\end{align*}  
		Since $\log y\leq0$ for $0<y\leq1$, we have
		\begin{align*}
			I_N
			&\leq\int_0^1\exp\left(-(b+1)y\right)\,dy
			\leq\frac{1}{b+1}
			=O\left(\frac{1}{\log N}\right).
		\end{align*}
		Thus, combining the above three cases with \eqref{eq-pf11},
		we obtain
		\begin{align*}
			\frac{Z_I(N)}{p(N)^2}
			&=I_N+O\left(\frac{\log N}{\sqrt{N}}\right).
		\end{align*}
		This completes the proof.
	\end{proof}  
	We are now ready to prove Theorem~\ref{thm-typeI3}.
	\begin{proof}[\textbf{\boldmath Proof of Theorem~\ref{thm-typeI3}}] 
		From Proposition~\ref{prop-ZI}, we know that 
		\begin{align*}
			I_N=\int_{0}^{1}\exp\left(-(b+1)y\right)\exp(y\log y)dy.    
		\end{align*}
		Since $0< y\le 1$, we have $\exp(y\log y)=1+y\log y+O(y^{2}(\log y)^{2})$.Hence\footnote{Alternatively,
			$I_N=\sum_{k=0}^{m}\frac{\kappa_k}{r^{k+1}}
			+O_m(r^{-m-2})$, where
			$\kappa_k=\frac{1}{k!}\int_0^\infty e^{-x}x^k
			(\log x+\gamma-1)^k\,dx$ and $r>1$ is the larger real
			solution of $r-\log r=\log\frac{\sqrt{6N}}{\pi}+\gamma$
			for $N\geq4$.}, 
		\begin{align*}
			I_N=\int_{0}^{\infty}\exp\left(-(b+1)y\right)(1+y\log y)dy-T(b)+O\left(\int_{0}^{1}\exp\left(-(b+1)y\right)y^{2}(\log y)^{2}dy\right),   
		\end{align*}
		where 
		\begin{align*}
			T(b)&=\int_{1}^{\infty}\exp\left(-(b+1)y\right)(1+y\log y)dy\le \int_{1}^{\infty}\exp\left(-(b+1)y\right)(1+y^{2})dy  \\
			&\le \exp(-b)\int_{1}^{\infty}\exp\left(-y\right)(1+y^{2})dy \ll \exp(-b).
		\end{align*}
		One can easily show that
		\begin{align*}
			E(b)=\int_{0}^{1}\exp\left(-(b+1)y\right)y^{2}(\log y)^{2}dy=O\left(\frac{(\log b)^{2}}{b^{3}}\right).
		\end{align*}
		Using the identities
		$\int_0^\infty e^{-cy}\,dy=\frac{1}{c}$ and
		$\int_0^\infty e^{-cy}y\log y\,dy
		=\frac{1-\gamma-\log c}{c^2}$ for $c>0$,
		which follow from the integral representation of the
		Gamma function and its derivative, we obtain
		\begin{align*}
			I_N=\frac{1}{b+1}
			+\frac{1-\gamma-\log(b+1)}{(b+1)^2}
			+O\left(\frac{(\log b)^2}{b^3}\right).
		\end{align*}
		Applying the expansions $\frac{1}{1+b}=\frac{1}{b}-\frac{1}{b^{2}}+O(b^{-3})$, $\frac{1}{(b+1)^{2}}=\frac{1}{b^{2}}+O(b^{-3})$ and $\log (b+1)=\log b +\frac{1}{b}+O(b^{-2})$, we obtain
		\begin{align}\label{eq-IN1}
			I_N=\frac{1}{b}-\frac{\log b+\gamma}{b^{2}}+ O\left(\frac{(\log b)^{2}}{b^{3}}\right).  
		\end{align}
		Recall that $b=\log \frac{\sqrt{6N}}{\pi}=\frac{\log N}{2}+a$, where $a=\log \frac{\sqrt{6}}{\pi}$. Again, using the similar kind of expansions $\frac{1}{b}=\frac{2}{\log N}-\frac{4a}{(\log N)^{2}}+O\left((\log N)^{-3}\right)$, $\frac{1}{b^{2}}=\frac{4}{(\log N)^{2}}+O\left((\log N)^{-3}\right)$ and $\log b=\log \log N-\log 2+O((\log N)^{-1})$, we derive
		\begin{align*}
			I_N&=\frac{2}{\log N}-\frac{4}{(\log N)^{2}}\left(\log \log N+\gamma+\log \frac{\sqrt{6}}{2\pi} \right) +O\left(\frac{(\log \log N)^{2}}{(\log N)^{3}}\right) \\
			&=\frac{2}{\log N}\left(1-\frac{2\eta_N}{\log N}+O\left(\frac{(\log \log N)^{2}}{(\log N)^{2}}\right)\right).
		\end{align*}
		By Proposition~\ref{prop-ZI}, we have 
		\begin{align*}
			Z_I(N)&=\frac{2\, p(N)^{2}}{\log N}\left(1-\frac{2\eta_N}{\log N}+O\left(\frac{(\log \log N)^{2}}{(\log N)^{2}}\right)\right).
		\end{align*}
		The next term can be obtained by expanding
		$\exp(y\log y)$ up to the third term, namely,
		\begin{align*}
			\exp(y\log y)
			=1+y\log y+\frac{y^2(\log y)^2}{2}
			+O\left(y^3|\log y|^3\right).
		\end{align*}
		This completes the proof.
	\end{proof}
	\section{Proofs of Theorem~\ref{theorem-1.2} and Theorem~\ref{thm-typeII1} }\label{sec-ZIIN}
	In this section, we first establish a lower bound for 
	$Z_{II}(N)-Z_{I}(N)$ and then use this bound to derive 
	a lower bound for $Z(N)$. Before proceeding to the proofs 
	of the main theorems, we establish the following auxiliary lemmas.
	\begin{lemma}\label{lemma-2.2II}
		For $u=u_t$ and $w=u_s$ satisfying \eqref{eq-range}, we have
		\begin{align*}
			\frac{p_t(N-s-t)}{p(N)}
			\geq q^{s+t}\left(1+O\left(\frac{\log b}{b}\right)\right).
		\end{align*}
	\end{lemma}
	
	\begin{proof}
		Let $m=s+t$ and $n=N-m$. From the proof of 
		Lemma~\ref{lemma-2.1}, we have $s,t\leq\Lambda(b+3\log b)$.
		Thus, $m\leq 3\Lambda b$ for sufficiently large $N$.
		Since
		\begin{align*}
			\frac{2\pi}{\sqrt{6}}\left(\sqrt{N}-\sqrt{N-m}\right)
			&=\frac{m}{\Lambda}
			+O\left(\frac{m^2}{N^{3/2}}\right)=\frac{m}{\Lambda}
			+O\left(\frac{b^2}{\Lambda}\right),
		\end{align*}
		and $\frac{N}{N-m}=1+O\left(\frac{b}{\Lambda}\right)$, using (\ref{eq-hardy}) we obtain
		\begin{align}\label{eq-pn}
			\frac{p(n)}{p(N)}
			=q^m\left(1+O\left(\frac{b^2}{\Lambda}\right)\right).
		\end{align}
		A partition of $n$ that is not counted by $p_t(n)$ contains 
		at least one part $k>t$. Removing one part $k$ from such a 
		partition gives a partition of $n-k$. Therefore,
		\begin{align*}
			p(n)-p_t(n)\leq\sum_{t<k\leq n}p(n-k).
		\end{align*}
		For $k\leq \frac{n}{2}$, using the Hardy--Ramanujan formula and
		\begin{align*}
			\sqrt{n}-\sqrt{n-k}
			\geq\frac{k}{2\sqrt{n}}
			\geq\frac{k}{2\sqrt{N}},
		\end{align*}
		we obtain $p(n-k)\leq 3q^kp(n)$ for sufficiently large $N$.
		For $k>\frac{n}{2}$, we have
		\begin{align*}
			\sum_{\frac{n}{2}<k\leq n}p(n-k)
			\leq n\,p\left(\left\lfloor \frac{n}{2}\right\rfloor\right)
			=O\left(\frac{p(n)}{\Lambda}\right),
		\end{align*}
		where the last estimate follows from the Hardy--Ramanujan formula.
		Combining these estimates, we obtain
		\begin{align*}
			\frac{p(n)-p_t(n)}{p(n)}
			&\leq 3\sum_{k>t}q^k+O\left(\frac{1}{\Lambda}\right)=\frac{3q^{t+1}}{1-q}+O\left(\frac{1}{\Lambda}\right)\leq\frac{6u}{b}+O\left(\frac{1}{\Lambda}\right)\\
			&\leq\frac{7u}{b}
			\leq\frac{7H}{b},
		\end{align*}
		since $\frac{1}{1-q}\leq 2\Lambda$, $\Lambda q^t=\frac{u}{b}$,
		and $\frac{1}{\Lambda}=o\left(\frac{u}{b}\right)$.
		Thus, using $H=7\log b$, we obtain
		\begin{align*}
			\frac{p_t(n)}{p(n)}
			\geq 1-\frac{49\log b}{b}.
		\end{align*}
		Combining this estimate with \eqref{eq-pn}, and noting that
		$\frac{b^2}{\Lambda}=o\left(\frac{\log b}{b}\right)$, we obtain
		\begin{align*}
			\frac{p_t(N-s-t)}{p(N)}
			&=\frac{p_t(n)}{p(n)}\frac{p(n)}{p(N)}\geq q^{s+t}\left(1+O\left(\frac{\log b}{b}\right)\right).
		\end{align*}
		This completes the proof.
	\end{proof}
	The following lemma will be useful in establishing a lower 
	bound for $D_2(N)$.
	\begin{lemma}\label{lemma-2.3II}
		We have
		\begin{align*}
			\int_{0}^{\infty}\int_{0}^{u}e^{-u}\left(1-e^{-w}\right)dw\,du=\frac{1}{2}.
		\end{align*}
		Moreover, the part of this integral with $w<b^{-2}$ or $u>H$ is $O(b^{-4})$.
	\end{lemma}
	\begin{proof}
		Since the integrand is non-negative, we may change the order of integration to obtain
		\begin{align*}
			I=   \int_{0}^{\infty}\int_{0}^{u}e^{-u}\left(1-e^{-w}\right)dw\,du= \int_{0}^{\infty}\int_{w}^{\infty}e^{-u}\left(1-e^{-w}\right)du\,dw.
		\end{align*}
		For fixed $w$, $\int_{w}^{\infty}e^{-u}du=e^{-w}$. So the integral is
		\begin{align*}
			\int_{0}^{\infty}\left(1-e^{-w}\right)e^{-w}dw=1-\frac{1}{2}=\frac{1}{2}.
		\end{align*}
		Since $1-e^{-w}\le w$, the part with $w<b^{-2}$ is at most 
		\begin{align*}
			I_1&=  \int_{0}^{b^{-2}}\int_{w}^{\infty}e^{-u}\left(1-e^{-w}\right)du\,dw\le   \int_{0}^{b^{-2}}\int_{w}^{\infty}we^{-u}du\,dw\\
			&\le \int_{0}^{b^{-2}}we^{-w}dw\le \frac{1}{2b^{4}}.
		\end{align*}
		Since $0\le 1-e^{-w}\le 1$, the contribution from the region $u>H$ is 
		\begin{align*}
			I_2 &=\int_{H}^{\infty}\int_{0}^{u}e^{-u}\left(1-e^{-w}\right)dw\,du\le  \int_{H}^{\infty}ue^{-u}\, du\\
			& \le (H+1)e^{-H}=O\left(\frac{\log b}{b^{7}}\right)=O\left(b^{-4}\right), \quad \text{as $H=7\log b$}.
		\end{align*}
		This completes the proof.
	\end{proof}
	We now turn to the proof of Theorem~\ref{thm-typeII1}.
	\begin{proof}[\textbf{\boldmath Proof of Theorem~\ref{thm-typeII1}}]
		Since all the terms in \eqref{eq-D2} are non-negative,
		we restrict the summation to the pairs $(s,t)$ satisfying
		\eqref{eq-range}. Thus,
		\begin{align}\label{eq-step1}
			\frac{D_2(N)}{p(N)^2}
			\geq\sum_{b^{-2}\leq u_s<u_t\leq H}
			\frac{c_t(N)-c_{s,t}(N)}{p(N)}
			\cdot\frac{p_t(N-s-t)}{p(N)}.
		\end{align}
		By \eqref{eq-ct} and \eqref{eq-cst}, we have
		\begin{align*}
			\frac{c_t(N)-c_{s,t}(N)}{p(N)}
			\geq e^{-v_t}\left(1-e^{-v_s}\right)
			+O\left(\frac{(\log b)^2}{b}\right).
		\end{align*}
		By Lemma~\ref{lemma-2.1}, we have $v_s\geq w$, and hence
		$1-e^{-v_s}\geq 1-e^{-w}$. Also, using
		$v_t\leq u+\frac{3u\log b}{b}$ and the inequality
		$e^{-x}\geq 1-x$, we obtain
		\begin{align*}
			e^{-v_t}
			&\geq e^{-u}\exp\left(-\frac{3u\log b}{b}\right)\geq e^{-u}\left(1-\frac{3u\log b}{b}\right)\geq e^{-u}-\frac{3H\log b}{b}.
		\end{align*}
		Since $H=7\log b$, it follows that
		\begin{align*}
			\frac{c_t(N)-c_{s,t}(N)}{p(N)}
			\geq e^{-u}\left(1-e^{-w}\right)
			+O\left(\frac{(\log b)^2}{b}\right).
		\end{align*}
		Combining this estimate with Lemma~\ref{lemma-2.2II},
		and using the facts that $c_t(N)-c_{s,t}(N)\geq 0$
		and $0\leq e^{-u}(1-e^{-w})\leq 1$, we obtain
		\begin{align}\label{eq-step2}
			\frac{c_t(N)-c_{s,t}(N)}{p(N)}
			\cdot\frac{p_t(N-s-t)}{p(N)}
			\geq q^{s+t}\left(
			e^{-u}\left(1-e^{-w}\right)
			+O\left(\frac{(\log b)^2}{b}\right)\right).
		\end{align}
		Since $u_t=b\Lambda q^t$, we have $u_t-u_{t+1}=(1-q)u_t.$
		Hence,
		\begin{align}\label{eq-jacobian}
			q^t
			&=\frac{u_t-u_{t+1}}{b\Lambda(1-q)}=\frac{u_t-u_{t+1}}{b}
			\left(1+O\left(\frac{1}{\Lambda}\right)\right),
		\end{align}
		where we have used
		$\Lambda(1-q)=1+O\left(\frac{1}{\Lambda}\right)$.
		Similarly,
		\begin{align*}
			q^s=\frac{u_s-u_{s+1}}{b}
			\left(1+O\left(\frac{1}{\Lambda}\right)\right).
		\end{align*}
		Let $G(u,w)=e^{-u}\left(1-e^{-w}\right).$ Then, by \eqref{eq-jacobian}, we obtain
		\begin{align*}
			&\sum_{b^{-2}\leq u_s<u_t\leq H}
			q^{s+t}G(u_t,u_s)\\
			&\quad=\frac{1}{b^2}
			\left(1+O\left(\frac{1}{\Lambda}\right)\right)
			\sum_{b^{-2}\leq u_s<u_t\leq H}
			G(u_t,u_s)(u_t-u_{t+1})(u_s-u_{s+1}).
		\end{align*}
		The sum on the right-hand side is a Riemann sum
		corresponding to the region $b^{-2}<w<u<H$.
		Moreover,
		\begin{align*}
			u_t-u_{t+1}=(1-q)u_t\leq\frac{H}{\Lambda}.
		\end{align*}
		Since $0\leq G(u,w)\leq 1$ and
		\begin{align*}
			\left|\frac{\partial G}{\partial u}\right|\leq 1
			\qquad\text{and}\qquad
			\left|\frac{\partial G}{\partial w}\right|\leq 1,
		\end{align*}
		the variation of $G$ over each rectangle is at most
		$\frac{2H}{\Lambda}$.
		
		The total area of these rectangles is $O(H^2)$.
		Also, the rectangles intersecting the boundary of the
		region $b^{-2}<w<u<H$ have total area
		$O\left(\frac{H^2}{\Lambda}\right)$, since the boundary
		has length $O(H)$ and the maximum side length of
		each rectangle is $\frac{H}{\Lambda}$.
		Therefore, the difference between the Riemann sum
		and the corresponding integral is
		\begin{align*}
			O\left(\frac{H^3}{\Lambda}\right)
			+O\left(\frac{H^2}{\Lambda}\right)
			=O\left(\frac{H^3}{\Lambda}\right).
		\end{align*}
		Hence,
		\begin{align}\label{eq-step3}
			&\sum_{b^{-2}\leq u_s<u_t\leq H}
			q^{s+t}e^{-u_t}\left(1-e^{-u_s}\right)
			\nonumber\\
			&\quad=\frac{1}{b^2}
			\left(\int_{b^{-2}}^H\int_{b^{-2}}^u
			e^{-u}\left(1-e^{-w}\right)\,dw\,du
			+O\left(\frac{H^3}{\Lambda}\right)\right).
		\end{align}
		Similarly, taking $G(u,w)=1$, we obtain
		\begin{align}\label{eq-step3-error}
			\sum_{b^{-2}\leq u_s<u_t\leq H}q^{s+t}
			\leq\frac{2H^2}{b^2}
		\end{align}
		for sufficiently large $N$. Substituting \eqref{eq-step2} into \eqref{eq-step1}
		and using \eqref{eq-step3} and \eqref{eq-step3-error},
		we obtain
		\begin{align*}
			\frac{D_2(N)}{p(N)^2}
			&\geq\frac{1}{b^2}
			\int_{b^{-2}}^H\int_{b^{-2}}^u
			e^{-u}\left(1-e^{-w}\right)\,dw\,du+O\left(\frac{H^3}{b^2\Lambda}\right)
			+O\left(\frac{H^2(\log b)^2}{b^3}\right).
		\end{align*}
		Since $H=7\log b$ and $\Lambda=e^b$, we have
		\begin{align*}
			\frac{H^3}{b^2\Lambda}
			=o\left(\frac{(\log b)^4}{b^3}\right)
			\qquad\text{and}\qquad
			\frac{H^2(\log b)^2}{b^3}
			=O\left(\frac{(\log b)^4}{b^3}\right).
		\end{align*}
		Moreover, by Lemma~\ref{lemma-2.3II}, we have
		\begin{align*}
			\int_{b^{-2}}^H\int_{b^{-2}}^u
			e^{-u}\left(1-e^{-w}\right)\,dw\,du
			=\frac{1}{2}+O(b^{-4}).
		\end{align*}
		Hence,
		\begin{align*}
			\frac{D_2(N)}{p(N)^2}
			&\geq\frac{1}{b^2}\left(\frac{1}{2}+O(b^{-4})\right)
			+O\left(\frac{(\log b)^4}{b^3}\right)=\frac{1}{2b^2}
			+O\left(\frac{(\log b)^4}{b^3}\right).
		\end{align*}
		Since $D_2(N)\leq Z_{II}(N)-Z_I(N)$ and
		$b=\frac{\log N}{2}+\log\frac{\sqrt{6}}{\pi}$, we have
		\begin{align*}
			\frac{1}{2b^2}
			&=\frac{2}{(\log N)^2}
			+O\left(\frac{1}{(\log N)^3}\right).
		\end{align*}
		Hence,
		\begin{align*}
			\frac{Z_{II}(N)-Z_I(N)}{p(N)^2}
			&\geq\frac{D_2(N)}{p(N)^2}\geq\frac{2}{(\log N)^2}
			+O\left(\frac{(\log\log N)^4}{(\log N)^3}\right)
		\end{align*}
		This completes the proof.
	\end{proof}
	\begin{proof}[\textbf{\boldmath Proof of Theorem~\ref{theorem-1.2} }]
		Combining Theorem~\ref{thm-typeII1}, Proposition~\ref{prop-ZI}
		and \eqref{eq-IN1}, we obtain
		\begin{align*}
			\frac{Z_{II}(N)}{p(N)^{2}}&\ge \frac{Z_I(N)}{p(N)^{2}}+\frac{1}{2b^2}
			+O\left(\frac{(\log b)^4}{b^3}\right)\\
			&=\frac{1}{b}-\frac{\log b+\gamma -\frac{1}{2}}{b^{2}}+O\left(\frac{(\log b)^4}{b^3}\right).
		\end{align*}
		Then, using a calculation similar to that used to simplify $I_N$ 
		in \eqref{eq-IN1} in the proof of Theorem~\ref{thm-typeI3}, we obtain
		\begin{align*}
			Z_{II}(N)\ge \frac{2\,p(N)^{2}}{\log N}\left(1-\frac{4\log \log N-B}{2\log N}+O\left(\frac{(\log \log N)^{4}}{(\log N)^{2}}\right)\right),   
		\end{align*}
		where $B=2-4\gamma +4\log \frac{2\pi}{\sqrt{6}}$. Since $Z(N)\geq Z_{II}(N)$, we obtain
		\begin{align*}
			Z(N)\ge \frac{2\,p(N)^{2}}{\log N}\left(1-\frac{4\log \log N-B}{2\log N}+O\left(\frac{(\log\log N)^4}{(\log N)^2}\right)\right).   
		\end{align*}
		This completes the proof.
	\end{proof}
	
	\section{Acknowledgments}
	
	J. Barman is deeply thankful to the University Grants Commission (UGC), India, for their invaluable support through the Fellowship Programme. K. Mahatab is supported by the ARG-MATRICS Programme (grant no. ANRF/ARGM/2025/002540/MTR).
			
\end{document}